\documentclass[11pt,letterpaper]{article}

\usepackage[margin=1in]{geometry}
\usepackage{setspace}

\usepackage{amsmath,amssymb,amsfonts}
\usepackage{amsthm}
\usepackage{bm}
\usepackage{algorithm}
\usepackage{algorithmic}
\usepackage{graphicx}
\usepackage{subfigure}
\usepackage{textcomp}
\usepackage{xcolor}
\usepackage{booktabs}
\usepackage{array}
\usepackage{float}
\usepackage{url}
\usepackage[authoryear,round]{natbib}
\usepackage{hyperref}

\newcommand{\co}[0]{CO\textsubscript{2} }

\theoremstyle{definition}
\newtheorem{theorem}{\textbf{Theorem}}
\newtheorem{definition}{\textbf{Definition}}

\newtheorem{proposition}{\textbf{Proposition}}
\newtheorem{remark}{\textbf{Remark}}
\newtheorem{assumption}{\textbf{Assumption}}
\newtheorem{lemma}{\textbf{Lemma}}
\newtheorem{corollary}{\textbf{Corollary}}
\newtheorem*{intuition}{\textbf{Intuition}}

\title{Climate Leadership and Policy Diffusion in a Trade-Mediated Network Game}
\author{Zhiyuan Fan\footnotemark[1], Tianyi Lin\footnotemark[2], Bolun Xu\footnotemark[3]}
\date{November 2026}

\begin{document}

\maketitle

\footnotetext[1]{Department of Earth and Environmental Engineering, Columbia University, USA. Current affiliation: John A. Paulson School of Engineering and Applied Sciences, Harvard University, USA. Correspondence: zhiyuan\_fan@seas.harvard.edu}
\footnotetext[2]{Department of Industrial Engineering and Operations Research, Columbia University, USA.}
\footnotetext[3]{Department of Earth and Environmental Engineering, Columbia University, USA.}

\renewcommand{\thefootnote}{\arabic{footnote}}
\setcounter{footnote}{0}

\begin{abstract}
The conventional public-good benchmark explains free-riding in climate mitigation but does not generate reinforcing responses across countries. We develop a heterogeneous network game combining domestic mitigation costs, global climate damages, and trade-mediated policy misalignment costs. We characterize conditions under which alignment incentives make mitigation efforts strategic complements and the game supermodular. Under contractive best responses, we establish equilibrium uniqueness and show that adjustments based only on local payoff comparisons enter an equilibrium neighborhood in finite time, with approximation error vanishing as the step size decreases. We then introduce a two-stage public-commitment extension of the game and establish conditions for a country to make a self-beneficial commitment above its simultaneous Nash effort by inducing greater mitigation from followers. Sequential commitments can further raise mitigation, and a protocol with fixed positive commitment steps terminates in finitely many iterations. If a commitment is relaxed after followers respond, however, the leader benefits from revising its effort downward while holding their actions fixed. Global numerical illustrations show network amplification, qualitative correspondence with selected observed pledge patterns, and sensitivity to commitment reversal and trade-mediated influence. The framework explains how climate leadership can be privately beneficial while remaining vulnerable to reversal.
\end{abstract}

\vspace{15pt}

\noindent\textbf{Keywords:} Network games; Supermodular games; International climate cooperation; Strategic commitment; International trade.

\newpage
\section{Introduction}

International climate mitigation is a difficult coordination problem: its costs are immediate and largely domestic, whereas its benefits unfold over longer horizons and depend on collective action \citep{winning_nationally_2019, calvin_ipcc_2023}. Countries choose mitigation independently while jointly determining the global climate outcome, creating a decentralized public-good game \citep{wood_climate_2011}. Because each country bears its own mitigation costs while capturing only a fraction of the global benefit, it has an incentive to free-ride on others’ efforts \citep{barrett_self-enforcing_1994,nordhaus_climate_2015}. This incentive leads to underprovision and makes ambitious unilateral action difficult to sustain.

Yet the evolution of national climate commitments over the past decade presents a pattern that is not readily reconciled with this classical benchmark. Europe was at the forefront of this shift, with the European Union establishing climate neutrality by 2050 as its long-term objective. Net-zero commitments subsequently diffused rapidly across other major economies, including the United States, China, and India, before becoming a near-global policy norm \citep{van_coppenolle_reframing_2023}. More broadly, empirical evidence on carbon-tariff adoption also identifies significant international policy diffusion, whereby adoption in one country increases the likelihood of subsequent adoption elsewhere \citep{linsenmeier_international_2022}. Under convex climate damages, however, stronger mitigation by one country weakly reduces others’ marginal incentives to mitigate. The conventional benchmark therefore provides no reinforcing response through which an ambitious commitment encourages greater mitigation elsewhere. At the same time, the proliferation of climate pledges has not guaranteed their durability: countries may revise, weaken, or reverse previously announced commitments, as illustrated by the repeated withdrawal of the United States from the Paris Agreement. We therefore study the private incentive to initiate ambitious mitigation, the follower responses it induces, and the subsequent incentives to reverse a commitment.

We propose that international economic networks constitute an additional component of the climate game, and use the global trade network as an observable proxy for the multiple channels through which economically connected countries influence one another's climate decisions. Some of this influence is exerted explicitly through policy instruments. The European Union's Carbon Border Adjustment Mechanism, for example, links the cost of accessing the European market to the emissions embedded in imported goods, thereby increasing the exposure of carbon-intensive producers to the climate policies adopted by their trading partners while limiting the competitive disadvantage faced by domestic producers subject to stricter regulation \citep{beaufils_assessing_2023,jakob_how_2022}. Trade and production networks can also transmit low-carbon technologies, climate-aligned investment opportunities, and reputational, diplomatic, and supply-chain pressures toward policy alignment \citep{pandey_beyond_2022,bandara_developing_2025,young_net_2023,jakob_how_2022,van_coppenolle_reframing_2023,grubb_carbon_2022}. We represent these mechanisms through a reduced-form alignment cost that depends on the difference between a country’s mitigation effort and a trade-weighted benchmark of its partners’ efforts. 

The framework links network structure, decentralized adjustment under limited information, and the private value of commitment within a common climate-mitigation game. Our contributions are fourfold:

\begin{itemize}
\item \textbf{Trade-mediated strategic complementarity.} We develop a network game with heterogeneous mitigation costs, climate exposure, and bilateral influence, and characterize when policy-alignment incentives make mitigation efforts strategic complements. The resulting supermodular structure supports equilibrium characterization and monotone comparative statics.

\item \textbf{Local ordinal adjustment with convergence guarantees.} We develop a decentralized adjustment rule requiring only ordinal comparisons among nearby policies. Under contractive best responses, every trajectory enters an explicitly bounded neighborhood of the unique continuous equilibrium in finite time, with approximation error vanishing as the policy step decreases.

\item \textbf{Privately beneficial leadership and commitment fragility.} A two-stage public-commitment extension of the same game establishes conditions for a country to benefit from committing above its simultaneous Nash effort by inducing follower mitigation. We also analyze sequential commitments and the incentive for downward myopic revision when a commitment is unexpectedly relaxed after followers respond.

\item \textbf{Global numerical illustrations and counterfactual analysis.} The numerical results illustrate mitigation amplification beyond leaders' direct contributions and qualitative correspondence with selected observed pledge patterns. Counterfactual analyses examine how commitment reversal and changes in trade-mediated influence affect these outcomes.
\end{itemize}

Section 2 develops the baseline model and motivates trade-mediated alignment. Sections 3 and 4 establish strategic complementarity, equilibrium properties, and local adjustment results. Section 5 analyzes leadership, sequential commitments, and reversal, with global numerical illustrations. Section 6 discusses implications for climate cooperation.

\section{Model Setup and Baseline Game}

Existing climate-game models examine both noncooperative mitigation and mechanisms for sustaining collective action, including coalition formation and climate clubs~\citep{wood_climate_2010,wood_climate_2011,barrett_self-enforcing_1994,decanio_game_2013,nordhaus_climate_2015}. We begin with a continuous mitigation game that allows countries to differ in emissions, mitigation costs, and climate exposure. This baseline isolates the conventional free-riding mechanism before trade-mediated policy misalignment is introduced.

\subsection{Mitigation Cost}

\emph{Mitigation costs}: the domestic costs of implementing policies and technologies that reduce emissions, are commonly described by marginal abatement cost curves. Ordering available options from lower to higher marginal cost motivates a convex cumulative cost, while allowing initial negative-cost opportunities from efficiency or technological improvements~\citep{kesicki_marginal_2012,subramanyam_energy_2017,sotiriou_cost-effectiveness_2019}. 

\begin{figure}[!htbp]
\centering
\subfigure{
\includegraphics[width=0.48\textwidth]{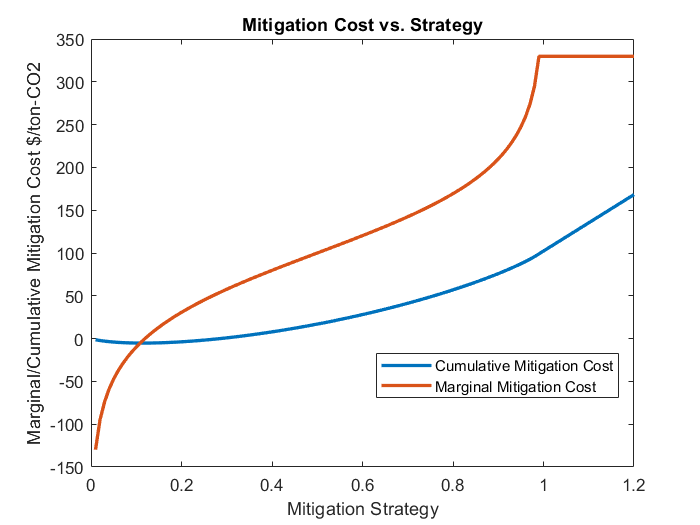}
}
\hfill
\subfigure{
\includegraphics[width=0.48\textwidth]{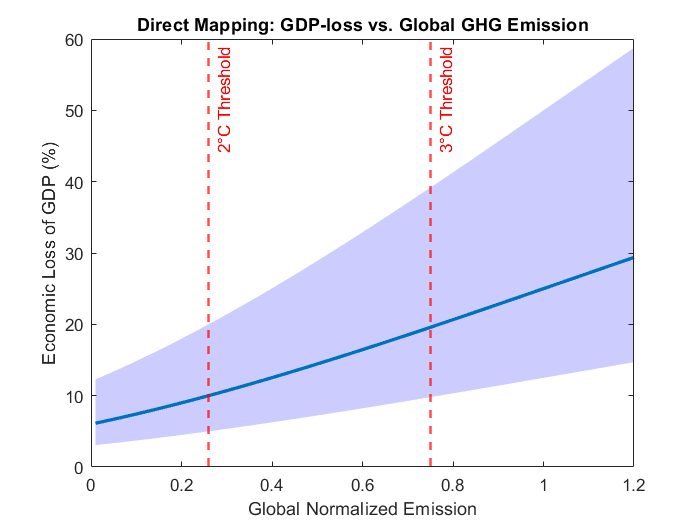}
}
\caption{\textbf{Mitigation and climate-burden cost curves illustrating natural convexity.} (\textbf{Left}) The panel illustrates the marginal abatement cost \(c_i'(s_i)\) and its integral \(c_i(s_i)-c_i(0)\), expressed per unit of baseline emissions. Total mitigation cost is obtained by multiplying the normalized cumulative cost by \(e_i\) by prioritizing lower-cost abatement opportunities than higher-cost ones. (\textbf{Right}) The climate-burden cost function, represented as a percentage of GDP loss, is modeled as a function of total global residual emissions normalized to the 2023 baseline level (a normalized value of 1 corresponds to 52.2 Gt/year). The function is strictly increasing, weakly convex, and approximately linear within localized segments. The shaded area covers a wide range of sensitivities used in this analysis.}
\label{fig:costs}
\end{figure}

Consider a set of countries \(N:=\{1,\ldots,n\}\). Country \(i\) chooses a mitigation effort \(s_i\in[0,1]\). Write \(s=(s_i)_{i\in N}\) for the effort profile and \(s_{-i}=(s_j)_{j\ne i}\) for the efforts of all other countries. Here \(s_i=0\) denotes no mitigation relative to country \(i\)'s baseline emissions \(e_i>0\), whereas \(s_i=1\) denotes full abatement. Country \(i\)'s mitigation cost is
\begin{equation*}
    f_i(s_i)
    =
    e_i c_i(s_i),
    \qquad i\in N,
\end{equation*}
Here \(c_i:[0,1]\to\mathbb{R}\) is country \(i\)'s strictly convex cumulative abatement cost per unit of baseline emissions; multiplication by \(e_i\) gives total mitigation cost. Figure~\ref{fig:costs} (left) illustrates the relationship between marginal and cumulative costs. In the numerical illustrations, dated mitigation pledges are mapped to this effort index through their cumulative emissions reductions over the simulation horizon, as described in Section~\ref{sec:data_code}.

\subsection{Climate Burden}

\emph{Climate burden} comprises adaptation expenditures and economic damages associated with the collective climate outcome. Climate-economy models relate these losses to global temperature and aggregate emissions~\citep{barrage_policies_2024,bilal_macroeconomic_2026}. Country-specific burdens vary with economic exposure, physical vulnerability, and adaptive capacity~\citep{ricke_country-level_2018,gazzotti_rice50_2022}. The corresponding marginal concept is the social cost of carbon, which measures the monetized marginal climate damages caused by one additional ton of \co emissions~\citep{nordhaus_revisiting_2017,barrage_policies_2024}.

Let aggregate residual emissions be
\begin{equation*}
    x(s)
    =
    \sum_{j\in N} e_j(1-s_j).
\end{equation*}
Country \(i\)'s climate burden is modeled as
\begin{equation*}
    g_i(s)
    =
    Y_i \Gamma_i\!\bigl(x(s)\bigr),
    \qquad i\in N,
\end{equation*}
where \(Y_i>0\) denotes the economic scale of exposure, measured by GDP, and \(\Gamma_i:\mathbb{R}_+\to\mathbb{R}_+\) is a country-specific damage function. We assume that \(\Gamma_i\) is strictly increasing and weakly convex in residual emissions (Figure~\ref{fig:costs} (right)), consistent with standard climate-economy specifications in which economic damages increase nonlinearly with the severity of climate change~\citep{barrage_policies_2024,bilal_macroeconomic_2026}. The linear specification \(\Gamma_i(x)=d_i x\) is recovered as a special case, where \(d_i\) represents a GDP-normalized marginal damage coefficient and \(Y_i d_i\) gives the corresponding monetary marginal climate burden per unit of emissions. Unlike mitigation cost, this term depends on the efforts of all countries through aggregate residual emissions.

\subsection{Baseline Climate Game}
\label{subsec:baseline_climate_game}

In the baseline game, country \(i\) minimizes the sum of its domestic mitigation cost and climate burden:
\begin{equation}
    J_i(s_i,s_{-i})
    =
    f_i(s_i)
    +
    g_i(s),
    \qquad i\in N,
    \label{eq:total_cost}
\end{equation}
Throughout, the primitive cost functions \(c_i\) and \(\Gamma_i\) are assumed to be twice continuously differentiable on open neighborhoods of their respective feasible domains.

\subsubsection{Free-Riding and Strategic Substitution}

Given that \(c_i\) is strictly convex and \(\Gamma_i\) is weakly convex for every \(i\in N\), the baseline game reproduces the classical free-riding effect.

\begin{proposition}[Free-riding]
\label{prop:free_riding}
Country \(i\)'s best response is weakly decreasing in the mitigation effort of every other country.
\end{proposition}

\begin{proof}
For every \(j\neq i\),
\begin{equation*}
    \frac{\partial^2 J_i(s)}
    {\partial s_i\,\partial s_j}
    =
    Y_i e_i e_j \Gamma_i''\!\bigl(x(s)\bigr)
    \geq 0.
\end{equation*}
Thus, \(J_i\) has increasing differences in \((s_i,s_j)\). Since each country minimizes its cost and \(c_i\) is strictly convex, the unique best response \(\operatorname{BR}_i(s_{-i})\) is weakly decreasing in \(s_j\). Equivalently, the utility \(u_i=-J_i\) has non-positive cross-partials, so mitigation efforts are strategic substitutes. Hence, greater mitigation by other countries weakly reduces country \(i\)'s optimal mitigation effort, capturing the free-riding effect.
\end{proof}

\subsubsection{Baseline Numerical Illustration}

\begin{figure}[H]
    \centering
    \includegraphics[width=0.75\linewidth]{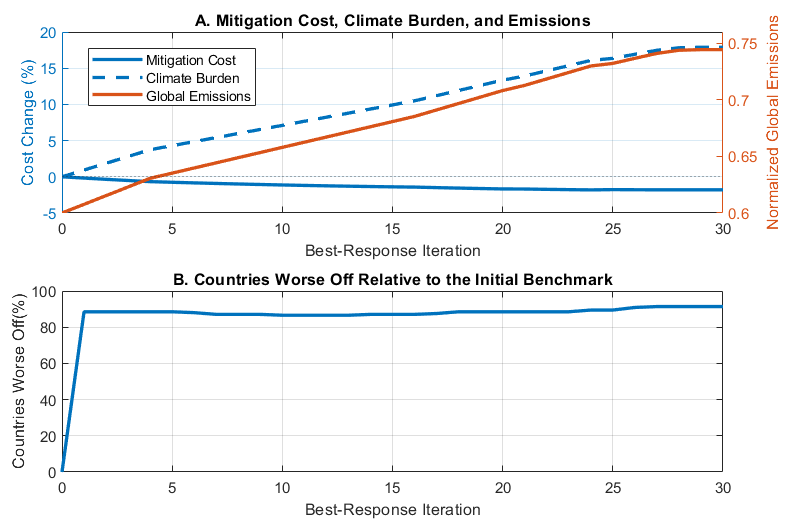}
    \caption{\textbf{Free-riding dynamics in the classical climate game.} The dynamics are initialized from a mitigation profile consistent with a 2\texorpdfstring{\(^\circ\)}{}C pathway. Panel (a) reports the evolution of aggregate mitigation cost, climate burden, and global emissions during adjustment. The system moves toward a low-mitigation equilibrium in which annual global emissions remain at approximately \(73\%\) of the current level, equivalent to about \(38\) Gt by 2100 and roughly consistent with a 3\texorpdfstring{\(^\circ\)}{}C pathway. Panel (b) reports the share of countries whose total cost exceeds its initial level; this share rises above \(90\%\).}
    \label{fig:classic_game_equilibrium}
\end{figure}

We illustrate the baseline game using the inputs described in Section~\ref{sec:data_code}. Starting from a mitigation profile consistent with a 2\texorpdfstring{\(^\circ\)}{}C pathway, the simulation converges to a lower-mitigation outcome with annual global emissions of approximately 38 Gt by 2100, roughly corresponding to a 3\texorpdfstring{\(^\circ\)}{}C pathway. More than 90\% of countries incur higher costs than under the initial profile (Figure~\ref{fig:classic_game_equilibrium}). This benchmark illustrates how individually motivated adjustments can worsen both climate outcomes and the costs borne by most countries.

\subsubsection{Potential-Game Structure}

\begin{intuition}
The potential structure provides a benchmark for decentralized adjustment. The following analysis identifies conditions under which heterogeneous national objectives admit a common potential, despite differences in mitigation costs and climate burdens.
\end{intuition}

The baseline formulation exhibits a useful potential-game structure~\citep{ozdaglar_network_2011, monderer_potential_1996}. Since \(Y_i>0\), normalizing the objective in \eqref{eq:total_cost} by country \(i\)'s GDP does not alter its best response or any Nash equilibrium. Define
\begin{equation*}
    \widetilde{J}_i(s)
    :=
    \frac{J_i(s)}{Y_i}
    =
    \frac{e_i}{Y_i}c_i(s_i)
    +
    \Gamma_i\!\bigl(x(s)\bigr).
\end{equation*}
Suppose that the normalized climate-burden functions have uniformly small, nonnegative curvature: for some small \(\varepsilon\geq0\),
\begin{equation*}
    0
    \leq
    \Gamma_i''(x)
    \leq
    \varepsilon,
    \qquad
    \text{for all } i\in N
    \text{ and all feasible } x.
\end{equation*}
Then the cross-partial asymmetry of the normalized game is uniformly small.

\begin{proposition}[Near-potential and exact potential structure]
\label{prop:potential_structure}
The normalized game has a near-potential structure in the sense that its cross-partial asymmetry is bounded by \(e_i e_j\varepsilon\) for every \(i\neq j\). If, in addition,
\begin{equation}
    \Gamma_i''(x)=\Gamma_j''(x),
    \qquad
    \text{for all } i,j\in N
    \text{ and all feasible } x,
    \label{eq:common_damage_curvature}
\end{equation}
then the normalized game is an exact potential game. In particular, this condition holds when the climate-burden functions are homogeneous across countries or heterogeneous but linear.
\end{proposition}

\begin{proof}
For every \(i\neq j\),
\begin{equation*}
    \frac{\partial^2 \widetilde{J}_i(s)}
    {\partial s_i\,\partial s_j}
    =
    e_i e_j\Gamma_i''\!\bigl(x(s)\bigr).
\end{equation*}
Therefore,
\begin{equation*}
    \left|
    \frac{\partial^2 \widetilde{J}_i}
    {\partial s_i\,\partial s_j}
    -
    \frac{\partial^2 \widetilde{J}_j}
    {\partial s_j\,\partial s_i}
    \right|
    =
    e_i e_j
    \left|
    \Gamma_i''(x)-\Gamma_j''(x)
    \right|
    \leq
    e_i e_j\varepsilon,
\end{equation*}
so the departure from the cross-partial symmetry required for an exact potential is bounded. Under \eqref{eq:common_damage_curvature}, the cross-partials are symmetric and the normalized game is an exact potential game. Equivalently, there exist a common function \(\Gamma\) and country-specific constants \(a_i,b_i\) such that
\begin{equation*}
    \Gamma_i(x)=\Gamma(x)+a_i x+b_i.
\end{equation*}
An exact potential is then
\begin{equation}
    \Phi(s)
    =
    \sum_{i\in N}
    \left[
        \frac{e_i}{Y_i}c_i(s_i)-e_i a_i s_i
    \right]
    +
    \Gamma\!\bigl(x(s)\bigr).
    \label{eq:general_exact_potential}
\end{equation}
In particular, heterogeneous linear climate-burden functions satisfy this condition because \(\Gamma_i''(x)=0\) for every \(i\in N\).
\end{proof}

\begin{remark}
Under the exact potential-game condition, since \(c_i\) is strictly convex for every \(i\in N\) and \(\Gamma\) is convex, the exact potential \(\Phi\) in \eqref{eq:general_exact_potential} is strictly convex on \([0,1]^n\). It therefore admits a unique global minimizer, which coincides with the unique Nash equilibrium of the game.
\end{remark}

Under the exact-potential condition, the baseline has a unique equilibrium, and every unilateral cost reduction decreases a common potential. This common descent structure makes convergence particularly tractable under limited information: countries need only compare their own costs to identify improvements that also reduce the potential. Yet this orderly adjustment benchmark offers an incomplete account of observed climate-policy dynamics, which feature uneven responses, shifting commitments, and reversals. Trade-mediated interactions introduce a richer strategic structure: alignment may generate reinforcing responses, while asymmetric bilateral influence need not preserve a potential. Losing the common descent structure also makes convergence under limited information a substantive question, since supermodularity alone does not guarantee convergence of local improvement dynamics. Sections 3 and 4 therefore revisit equilibrium and convergence using supermodularity and contraction.

\subsection{Trade Networks and Policy Misalignment}
\label{subsec:trade_misalignment}

To capture policy interactions through economic connections, we introduce a trade-weighted benchmark against which each country’s mitigation effort is compared~\citep{beaufils_assessing_2023,jakob_how_2022,pandey_beyond_2022,young_net_2023,grubb_carbon_2022}.

We represent these relationships through a nonnegative trade-influence matrix \(G\), where \(G_{ij}\) measures the importance of country \(j\)'s mitigation decision for country \(i\) through trade connections, \(G_{ii}=0\), and
\begin{equation*}
    \sum_{j\neq i}G_{ij}=1,
    \qquad i\in N.
\end{equation*}
Country \(i\)'s trade-weighted mitigation benchmark is
\begin{equation*}
    \bar{s}_i
    =
    \sum_{j\neq i}G_{ij}s_j,
\end{equation*}
giving the policy-misalignment index
\begin{equation}
    m_i(s)
    :=
    s_i-\bar{s}_i
    =
    s_i-\sum_{j\neq i}G_{ij}s_j,
    \qquad i\in N.
    \label{eq:misalignment_index}
\end{equation}
A larger absolute deviation represents greater policy misalignment. Because \(G_{ij}\) need not equal \(G_{ji}\), bilateral influence is directional. Section 3 introduces a cost of misalignment and characterizes when this interaction makes mitigation efforts strategic complements.

\section{Trade-mediated Game and Supermodularity}

\subsection{Model and Assumptions}

We incorporate trade-mediated policy misalignment into the baseline game by adding a third cost component:
\begin{equation}
    J_i(s_i,s_{-i})
    =
    f_i(s_i)
    +
    g_i(s)
    +
    h_i(s),
    \qquad i\in N,
    \label{eq:trade_mediated_game}
\end{equation}
We denote the resulting game defined by \eqref{eq:trade_mediated_game} as \(\mathcal{G}\). Using the misalignment index \(m_i(s)\) defined in \eqref{eq:misalignment_index}, we specify
\begin{equation*}
    h_i(s)
    =
    Y_i\kappa_i\phi_i\!\left(m_i(s)\right),
    \qquad i\in N,
\end{equation*}
Here \(\kappa_i\geq0\) measures country \(i\)'s sensitivity to policy misalignment, and \(\phi_i:\mathbb{R}\to\mathbb{R}_+\) specifies the associated penalty.

\begin{assumption}[Network-mediated misalignment]
\label{assumption:network_misalignment}
For every \(i\in N\), \(\kappa_i\geq0\), and \(\phi_i\) is continuously differentiable, convex, and minimized at \(m=0\). Whenever second-order derivatives are invoked, \(\phi_i\) is twice continuously differentiable.
\end{assumption}

The numerical illustrations use the quadratic specification \(\phi_i(m)=m^2\).

\begin{intuition}
When trading partners increase mitigation, the trade-weighted benchmark rises, creating an additional incentive for a country to increase its own effort. If this alignment effect outweighs the reduction in marginal climate benefits, mitigation efforts become strategic complements. Supermodularity formalizes these reinforcing responses~\citep{topkis_supermodularity_1998}.
\end{intuition}

\subsection{Supermodularity and Equilibrium Structure}

\begin{theorem}[Supermodularity]
\label{thm:supermodularity}
Suppose that
\begin{equation}
    \kappa_i G_{ij}\phi_i''\!\bigl(m_i(s)\bigr)
    \geq
    e_i e_j\Gamma_i''\!\bigl(x(s)\bigr),
    \qquad
    \forall s\in[0,1]^n,\ i\in N,\ j\neq i.
    \label{eq:supermodularity_condition}
\end{equation}
Then the game \(\mathcal{G}\) is supermodular.
\end{theorem}

\begin{proof}
The strategy set \([0,1]\) is a compact sublattice of \(\mathbb{R}\), and the payoffs are continuous. Since each strategy set is one-dimensional, supermodularity in a country's own strategy holds automatically. Since \(u_i=-J_i\), it remains to verify that \(u_i\) has increasing differences in \((s_i,s_j)\) for every \(j\neq i\).

Since the mitigation cost has zero cross-partials, for every \(j\neq i\),
\begin{equation*}
    \frac{\partial^2 u_i(s)}
    {\partial s_i\,\partial s_j}
    =
    Y_i
    \left[
        \kappa_i G_{ij}
        \phi_i''\!\bigl(m_i(s)\bigr)
        -
        e_i e_j
        \Gamma_i''\!\bigl(x(s)\bigr)
    \right]
    \geq 0,
\end{equation*}
where the inequality follows from \eqref{eq:supermodularity_condition}. Therefore, \(u_i\) has increasing differences in \((s_i,s_j)\) for every \(j\neq i\), and the game is supermodular~\citep{ozdaglar_network_2011,amir_supermodularity_2005}.
\end{proof}

\begin{corollary}[Linear or weakly convex climate burden]
\label{cor:weakly_convex_climate_burden}
The game is supermodular if the climate burden is linear. More generally, it remains supermodular under a weakly convex climate burden satisfying
\begin{equation*}
    0
    \leq
    \Gamma_i''\!\bigl(x(s)\bigr)
    \leq
    \varepsilon
    \leq
    \frac{
        \kappa_i G_{ij}\phi_i''\!\bigl(m_i(s)\bigr)
    }{
        e_i e_j
    },
    \qquad
    \forall s\in[0,1]^n,\ i\in N,\ j\neq i.
\end{equation*}
\end{corollary}

\begin{proof}
The bound implies \(e_i e_j\Gamma_i''(x(s))\leq\kappa_iG_{ij}\phi_i''(m_i(s))\), so Theorem~\ref{thm:supermodularity} applies; the linear case follows by setting \(\varepsilon=0\).
\end{proof}

Condition~\eqref{eq:supermodularity_condition} compares alignment incentives with the curvature of climate damages. A missing link \(G_{ij}=0\), as occurs in the numerical network, requires \(\Gamma_i\) to be affine over the feasible emissions range for this condition to hold globally. Aggregation may reduce missing links, but does not itself guarantee the inequality.

\begin{remark}[Misalignment and potential structure]
Even when the normalized baseline game satisfies the exact potential-game condition, the network-mediated misalignment cost generally breaks this structure by introducing asymmetric strategic interactions. In particular, the network contribution to the cross-effect of country \(j\)'s mitigation on country \(i\)'s normalized marginal cost is \(-\kappa_i G_{ij}\phi_i''(m_i(s))\), which need not equal the corresponding reverse effect \(-\kappa_j G_{ji}\phi_j''(m_j(s))\). Hence, the cross-partial symmetry required for an exact potential game does not generally hold.
\end{remark}

\paragraph{Properties of the supermodular game.}
Theorem~\ref{thm:supermodularity} implies the standard equilibrium properties of supermodular games~\citep{ozdaglar_network_2011,amir_supermodularity_2005}. The game \(\mathcal{G}\) admits at least one pure-strategy Nash equilibrium, and the equilibrium set forms a nonempty complete lattice under the componentwise order. Hence, there exist a smallest equilibrium \(s^{\min}\) and a largest equilibrium \(s^{\max}\), and every pure-strategy Nash equilibrium \(s^*\) satisfies
\begin{equation*}
    s^{\min}
    \leq
    s^*
    \leq
    s^{\max}.
\end{equation*}
These lattice properties allow equilibrium behavior and comparative statics to be characterized through the order structure.

\subsection{Monotone Comparative Statics}
\label{subsec:comparative_statics}

Having established supermodularity, we use monotone comparative statics to characterize how equilibrium mitigation efforts respond to economically meaningful changes. The extremal equilibria represent the lowest- and highest-effort outcomes consistent with decentralized incentives.

For mitigation-cost and climate-damage comparisons, introduce the shifters \(\alpha_i>0\) and \(\beta_i>0\), respectively:
\begin{equation*}
    f_i(s_i;\alpha_i)
    =
    e_i\alpha_i c_i(s_i),
    \qquad
    g_i(s;\beta_i)
    =
    Y_i\beta_i\Gamma_i\!\bigl(x(s)\bigr),
    \qquad i\in N.
\end{equation*}
The original game is recovered at \(\alpha_i=\beta_i=1\). For these comparisons, we additionally assume \(c_i'(s_i)\geq 0\) and \(\Gamma_i'(x)>0\) on the relevant domains. A lower \(\alpha_i\) then represents lower marginal mitigation costs, whereas a higher \(\beta_i\) represents greater sensitivity to climate damages.

\begin{proposition}[Mitigation costs and climate burden]
\label{prop:cs_cost_damage}
Suppose that the game remains supermodular throughout the parameter range being compared, with \(\Gamma_i''\) in \eqref{eq:supermodularity_condition} replaced by \(\beta_i\Gamma_i''\). If \(\beta'\geq\beta\) and \(\alpha'\leq\alpha\) componentwise, then
\begin{equation*}
    s^{\min}(\beta',\alpha')
    \geq
    s^{\min}(\beta,\alpha),
    \qquad
    s^{\max}(\beta',\alpha')
    \geq
    s^{\max}(\beta,\alpha).
\end{equation*}
\end{proposition}

\begin{proof}[Proof sketch]
For every \(i\in N\),
\begin{equation*}
    \frac{\partial^2 u_i}
    {\partial s_i\,\partial \beta_i}
    =
    Y_i e_i\Gamma_i'\!\bigl(x(s)\bigr)
    >
    0,
    \qquad
    \frac{\partial^2 u_i}
    {\partial s_i\,\partial \alpha_i}
    =
    -e_i c_i'(s_i)
    \leq
    0.
\end{equation*}
Thus, \(u_i\) has increasing differences in \((s_i,\beta_i)\) and \((s_i,-\alpha_i)\). Monotone comparative statics for supermodular games then yields the stated inequalities~\citep{ozdaglar_network_2011,amir_supermodularity_2005}.
\end{proof}

These changes can raise mitigation beyond the directly affected country because strategic complementarity transmits incentives through the network. The effect of alignment sensitivity instead depends on a country’s position relative to its trade-weighted benchmark.

\begin{proposition}[Misalignment Sensitivity and Lagging Countries]
\label{prop:cs_laggard}
Fix country \(i\) and \(s_{-i}\). For \(\kappa_i'\geq\kappa_i\), suppose that country \(i\)'s best responses satisfy
\begin{equation*}
    \operatorname{BR}_i(s_{-i};\kappa_i)
    \leq
    \bar{s}_i,
    \qquad
    \operatorname{BR}_i(s_{-i};\kappa_i')
    \leq
    \bar{s}_i.
\end{equation*}
Then
\begin{equation*}
    \operatorname{BR}_i(s_{-i};\kappa_i')
    \geq
    \operatorname{BR}_i(s_{-i};\kappa_i).
\end{equation*}
Equivalently, country \(i\)'s best response is nondecreasing in \(\kappa_i\) over any parameter range in which it remains weakly below its trade-weighted benchmark.
\end{proposition}

\begin{proof}[Proof sketch]
With \(s_{-i}\) fixed, \(\bar{s}_i\) is fixed, and
\begin{equation*}
    \frac{\partial^2 u_i}
    {\partial s_i\,\partial \kappa_i}
    =
    -Y_i\phi_i'\!\bigl(m_i(s)\bigr).
\end{equation*}
For \(s_i\leq\bar{s}_i\), \(m_i(s)\leq0\). Convexity of \(\phi_i\) and its minimum at zero imply \(\phi_i'(m_i(s))\leq0\), so the cross-partial is nonnegative. Hence the payoff has increasing differences in \((s_i,\kappa_i)\) on the fixed interval \([0,\bar{s}_i]\). Since both best responses lie in this interval, the unique best response cannot decrease as \(\kappa_i\) rises.
\end{proof}

Greater sensitivity to policy misalignment therefore weakly raises mitigation for a country whose best response remains below its trade-weighted benchmark. Under supermodularity, the resulting adjustment can induce further mitigation through the network.

\subsection{Summary}

The network term can generate strategic complementarity and ordered equilibrium responses even when the baseline’s potential structure is lost. These equilibrium properties do not by themselves describe how countries adjust with limited information. Section 4 develops a local ordinal process based on nearby payoff comparisons and establishes conditions for approaching equilibrium.

\section{Local Ordinal Dynamics and Convergence}
\label{sec:zo-supermodular}

\subsection{Motivation and Local Ordinal Decision-Making}
\label{subsec:zo-motivation}

Global best-response dynamics require a country to identify its preferred policy over the full feasible range, while gradient-based methods require marginal payoff information~\citep{ozdaglar_network_2011,milgrom_rationalizability_1990}. Neither assumption is particularly plausible in international climate policy. Countries face uncertainty about mitigation costs, climate exposure, and the economic consequences of other countries' commitments, and may therefore be unable to compute either a global best response or a payoff gradient, or even to quantify payoff levels precisely. We therefore consider a local ordinal adjustment process that requires neither precise payoff levels nor payoff gradients.

We model countries update one at a time in a fixed cyclic order. Each compares its current effort with the immediately higher and lower feasible levels, chooses its preferred option, and retains its current effort whenever it is locally optimal. We examine whether these local comparisons suffice to approach equilibrium.

\subsection{Discretized Dynamics and Convergence}
\label{subsec:zo_discretized_dynamics}

Fix a positive integer \(k\) and let \(\delta:=1/k\) denote the policy resolution. Each country chooses from the uniformly discretized strategy set
\begin{equation*}
    S_i^\delta
    :=
    \{0,\delta,2\delta,\ldots,1\},
    \qquad
    S^\delta
    :=
    \prod_{i\in N}S_i^\delta.
\end{equation*}
At its current strategy \(s_i\), country \(i\) compares only the feasible actions in the local neighborhood
\begin{equation*}
    \mathcal{N}_i^\delta(s_i)
    :=
    \{s_i-\delta,s_i,s_i+\delta\}
    \cap S_i^\delta.
\end{equation*}
Countries update asynchronously in a fixed cyclic order. When selected, country \(i\) chooses
\begin{equation*}
    T_i^\delta(s)
    \in
    \arg\max_{z_i\in\mathcal{N}_i^\delta(s_i)}
    u_i(z_i,s_{-i}),
\end{equation*}
with ties resolved in favor of the current strategy whenever \(s_i\) is locally optimal.

For the convergence analysis, we use the continuous best-response map as a stability benchmark. Strict concavity of each country's payoff in its own effort makes its continuous best response unique:
\begin{equation*}
    b_i(s_{-i})
    :=
    \arg\max_{z_i\in[0,1]}
    u_i(z_i,s_{-i}),
    \qquad
    B(s)
    :=
    \bigl(b_i(s_{-i})\bigr)_{i\in N}.
\end{equation*}
Countries need not compute this map when updating; their decisions use only local payoff comparisons. The Nash equilibria of the continuous game are precisely the fixed points \(B\)~\citep{ozdaglar_network_2011}.

\begin{assumption}[Contractive best-response stability]
\label{assumption:contractive_best_response}
There exists \(\rho\in[0,1)\) such that
\begin{equation}
    \lVert B(s)-B(s')\rVert_\infty
    \leq
    \rho\lVert s-s'\rVert_\infty,
    \qquad
    \forall s,s'\in[0,1]^n.
    \label{eq:contractive_best_response}
\end{equation}
\end{assumption}

\begin{lemma}[Uniqueness of the continuous equilibrium]
\label{lem:unique_continuous_equilibrium}
Under the contraction condition~\eqref{eq:contractive_best_response} in Assumption~\ref{assumption:contractive_best_response}, the continuous game admits a unique Nash equilibrium \(s^*\).
\end{lemma}

\begin{proof}
By the Banach fixed-point theorem, the contraction condition~\eqref{eq:contractive_best_response} ensures that \(B:[0,1]^n\to[0,1]^n\) admits a fixed point \(s^*\). If \(s^*\) and \(\hat{s}^*\) were two distinct fixed points, then
\begin{equation*}
    0
    <
    \lVert s^*-\hat{s}^*\rVert_\infty
    =
    \lVert B(s^*)-B(\hat{s}^*)\rVert_\infty
    \leq
    \rho\lVert s^*-\hat{s}^*\rVert_\infty
    <
    \lVert s^*-\hat{s}^*\rVert_\infty,
\end{equation*}
a contradiction.
\end{proof}

\begin{theorem}[Finite-time convergence to an equilibrium neighborhood]
\label{thm:ordinal_neighborhood_convergence}
Under the contraction condition~\eqref{eq:contractive_best_response}, from any initial grid profile \(s^0\in S^\delta\), the cyclic local ordinal dynamics enter in finite time and thereafter remain in the neighborhood
\begin{equation}
    \left\{
        s\in S^\delta:
        \lVert s-s^*\rVert_\infty
        \leq
        \frac{\delta}{1-\rho}
    \right\}.
    \label{eq:equilibrium_neighborhood}
\end{equation}
Consequently, the approximation error vanishes as \(\delta\to0\). Moreover, any terminal profile of the dynamics is a Nash equilibrium of the discretized game.
\end{theorem}

\begin{proof}[Proof sketch]
Let
\begin{equation*}
    D(s)
    :=
    \lVert s-s^*\rVert_\infty.
\end{equation*}
Since \(B(s^*)=s^*\), the contraction bound~\eqref{eq:contractive_best_response} implies
\begin{equation*}
    \left|b_i(s_{-i})-s_i^*\right|
    \leq
    \rho D(s),
    \qquad
    i\in N.
\end{equation*}
Strict concavity ensures that each nonstationary local update moves one grid step in the direction of the continuous best response. If the update overshoots that response, the overshoot is less than \(\delta\). Hence, after any individual update,
\begin{equation*}
    D(s^{t+1})
    \leq
    \max
    \left\{
        D(s^t),
        \rho D(s^t)+\delta
    \right\}.
\end{equation*}
If \(D(s^t)>\delta/(1-\rho)\), then \(\rho D(s^t)+\delta<D(s^t)\). Moreover, for every country attaining the maximal deviation,
\begin{equation*}
    \left|
        s_i^t-b_i(s_{-i}^t)
    \right|
    \geq
    (1-\rho)D(s^t)
    >
    \delta,
\end{equation*}
so that country moves one grid step toward \(s^*\) when selected. If \(M>\delta/(1-\rho)\) is the maximal deviation at the start of a cycle, no coordinate initially below \(M\) can reach \(M\) during that cycle, because any overshoot has deviation at most \(\rho M+\delta<M\). Thus, until the trajectory enters the neighborhood in \eqref{eq:equilibrium_neighborhood}, the maximal deviation cannot increase and strictly decreases after each complete cycle. Since \(S^\delta\) is finite, this occurs in finite time. The neighborhood is forward invariant because
\begin{equation*}
    \rho\frac{\delta}{1-\rho}
    +
    \delta
    =
    \frac{\delta}{1-\rho}.
\end{equation*}
Finally, if one complete cycle produces no change, every country is locally optimal on its grid. Strict concavity implies that local grid optimality is equivalent to global grid optimality, so the terminal profile is a Nash equilibrium of the discretized game.
\end{proof}

\begin{figure}[H]
    \centering
    \includegraphics[width=0.48\textwidth]{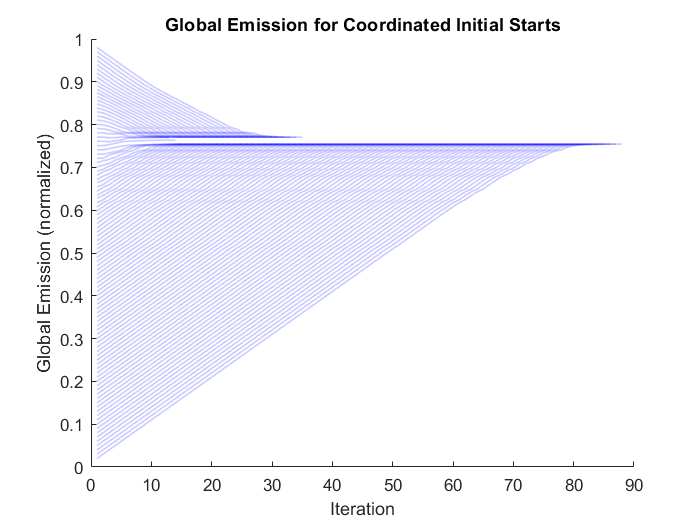}
    \hfill
    \includegraphics[width=0.48\textwidth]{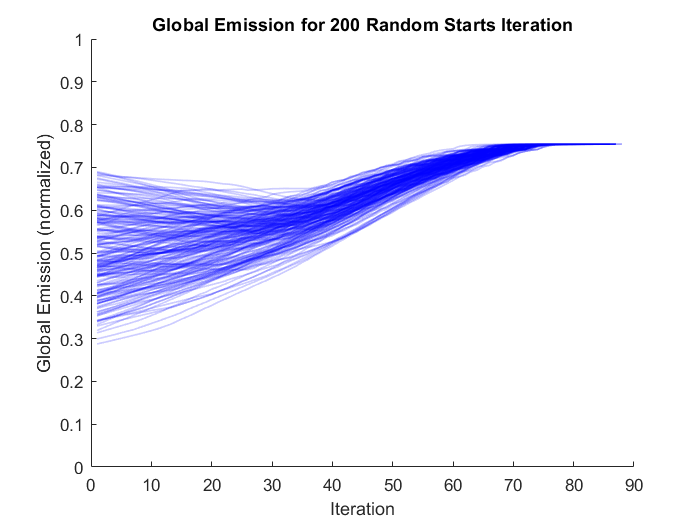}
    \caption{\textbf{Convergence trajectories of the local ordinal grid dynamics.} The grid spacing is \(\delta=0.01\), corresponding to 101 feasible mitigation levels and a one-percentage-point adjustment per update. \textbf{Left}: coordinated initializations in which all economies begin from the same mitigation level, including the extremal profiles \(s_i=0\) and \(s_i=1\) for all \(i\). \textbf{Right}: random initializations in which each economy's initial strategy is independently drawn. The horizontal axis reports complete update cycles, and the vertical axis reports aggregate global emissions.}
    \label{fig:global-emission-convergence}
\end{figure}

\begin{remark}[Multiplicity after discretization]
\label{rem:discretized_equilibrium_multiplicity}
The contraction condition~\eqref{eq:contractive_best_response} guarantees uniqueness of the continuous Nash equilibrium but does not imply uniqueness in the discretized game. Grid rounding may cause several neighboring grid profiles to satisfy the discretized best-response conditions. Nevertheless, every discretized Nash equilibrium \(s^{\delta,*}\) lies near the unique continuous equilibrium:
\begin{equation*}
    \lVert s^{\delta,*}-s^*\rVert_\infty
    \leq
    \frac{\delta}{1-\rho}.
\end{equation*}
Indeed, strict concavity implies \(\lVert s^{\delta,*}-B(s^{\delta,*})\rVert_\infty\leq\delta\), and therefore
\begin{equation*}
    \lVert s^{\delta,*}-s^*\rVert_\infty
    \leq
    \delta
    +
    \rho\lVert s^{\delta,*}-s^*\rVert_\infty.
\end{equation*}
Thus, multiple discretized equilibria may coexist, but they converge toward the same continuous equilibrium as the grid is refined.
\end{remark}

Across the sampled initializations, the local ordinal process terminates at nearby discretized equilibria, with random initializations typically requiring approximately 100 complete update cycles (Figure~\ref{fig:global-emission-convergence}). The variation across terminal profiles illustrates the multiplicity discussed in Remark~\ref{rem:discretized_equilibrium_multiplicity}. These simulations exhibit exact termination, while Theorem~\ref{thm:ordinal_neighborhood_convergence} guarantees finite-time entry into an equilibrium neighborhood.

\subsection{Contractive Stability of the Climate Network Game}
\label{subsec:zo_climate_contraction}

We next give sufficient curvature conditions under which the best-response map of the climate network game satisfies the contraction condition~\eqref{eq:contractive_best_response}. The key requirement is that the own-strategy curvature generated by mitigation costs is uniformly positive. Since \(m_i(s)\in[-1,1]\) and \(\phi_i\) is twice continuously differentiable, define
\begin{equation*}
    L_{\phi_i}
    :=
    \sup_{m\in[-1,1]}
    \phi_i''(m)
    <
    \infty.
\end{equation*}

\begin{proposition}[Contractive stability of the climate network game]
\label{prop:climate_contractive_stability}
Suppose that the conditions of Theorem~\ref{thm:supermodularity} hold and that each mitigation cost is uniformly strongly convex: for some \(\mu_i>0\),
\begin{equation}
    c_i''(s_i)
    \geq
    \mu_i,
    \qquad
    \forall s_i\in[0,1],\ i\in N.
    \label{eq:uniform_strong_convexity}
\end{equation}
Then the continuous best-response map satisfies the contraction inequality~\eqref{eq:contractive_best_response}, with a contraction coefficient bounded by
\begin{equation*}
    \rho
    \leq
    \max_{i\in N}
    \frac{
        Y_i\kappa_i L_{\phi_i}
    }{
        e_i\mu_i
        +
        Y_i\kappa_i L_{\phi_i}
    }
    <
    1.
\end{equation*}
\end{proposition}

\begin{proof}
At an interior best response \(s_i=b_i(s_{-i})\), the implicit-function theorem gives, for every \(j\neq i\),
\begin{equation*}
    \frac{\partial b_i(s_{-i})}{\partial s_j}
    =
    \frac{
        Y_i\left[
            \kappa_i G_{ij}\phi_i''\!\bigl(m_i(s)\bigr)
            -
            e_i e_j\Gamma_i''\!\bigl(x(s)\bigr)
        \right]
    }{
        e_i c_i''(s_i)
        +
        Y_i e_i^2\Gamma_i''\!\bigl(x(s)\bigr)
        +
        Y_i\kappa_i\phi_i''\!\bigl(m_i(s)\bigr)
    }.
\end{equation*}
These derivatives are nonnegative by supermodularity. Using \(\sum_{j\neq i}G_{ij}=1\), convexity of \(\Gamma_i\), and \eqref{eq:uniform_strong_convexity},
\begin{equation*}
    \sum_{j\neq i}
    \frac{\partial b_i(s_{-i})}{\partial s_j}
    \leq
    \frac{
        Y_i\kappa_i\phi_i''\!\bigl(m_i(s)\bigr)
    }{
        e_i\mu_i
        +
        Y_i\kappa_i\phi_i''\!\bigl(m_i(s)\bigr)
    }
    \leq
    \frac{
        Y_i\kappa_i L_{\phi_i}
    }{
        e_i\mu_i
        +
        Y_i\kappa_i L_{\phi_i}
    }
    <
    1.
\end{equation*}
The same Lipschitz bound extends to constrained best responses at the boundary of \([0,1]\), as shown in Appendix~\ref{app:proof_climate_contractive_stability}. Hence the sup-norm Lipschitz constant of the best-response map is uniformly bounded by \(\rho<1\), and \(B\) satisfies~\eqref{eq:contractive_best_response}.
\end{proof}

The uniform strong convexity of mitigation costs required by \eqref{eq:uniform_strong_convexity} therefore dampens the strategic response induced by network alignment. The result does not require a quadratic misalignment cost; any twice continuously differentiable convex specification with bounded curvature satisfies the same contraction bound, provided the supermodularity condition holds.

\subsection{The Simultaneous Noncooperative Equilibrium}
\label{subsec:noncooperative-equilibrium}

\begin{figure}[H]
    \centering
    \includegraphics[width=0.99\textwidth]{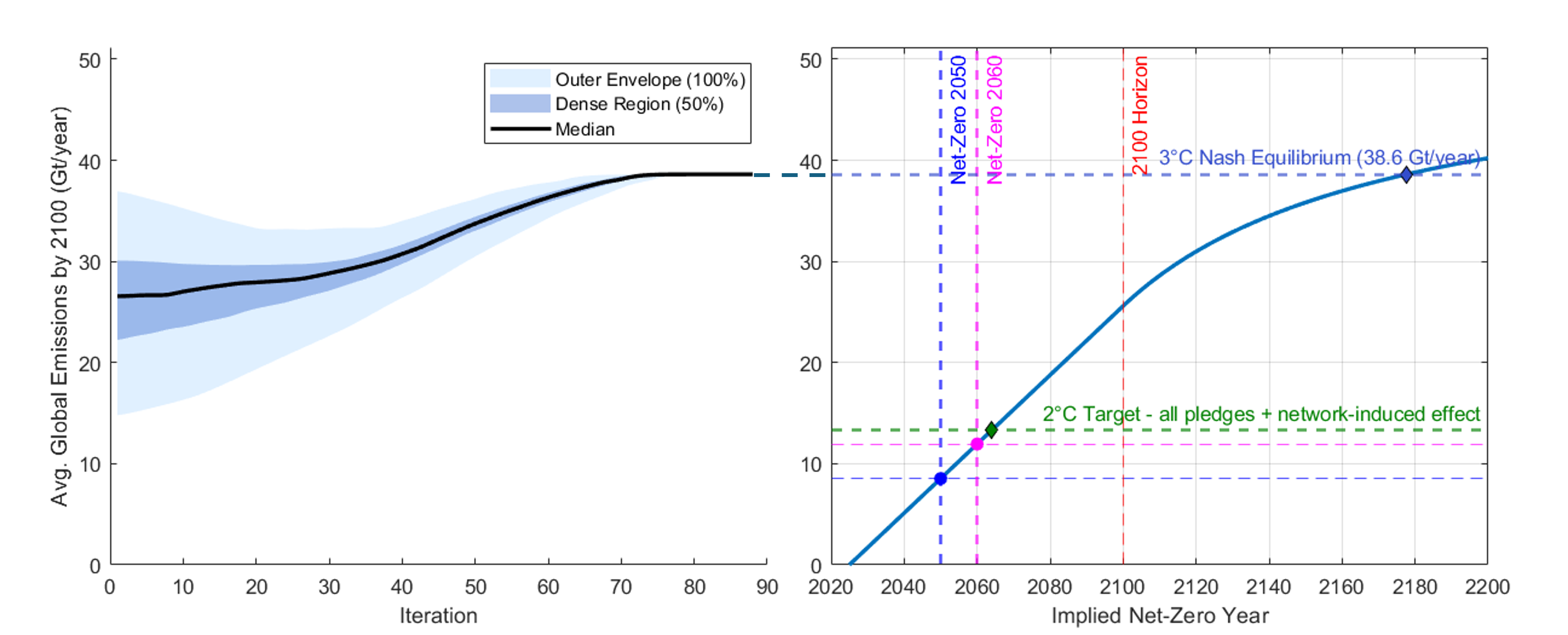}

    \vspace{0.5em}

    \includegraphics[width=0.99\textwidth]{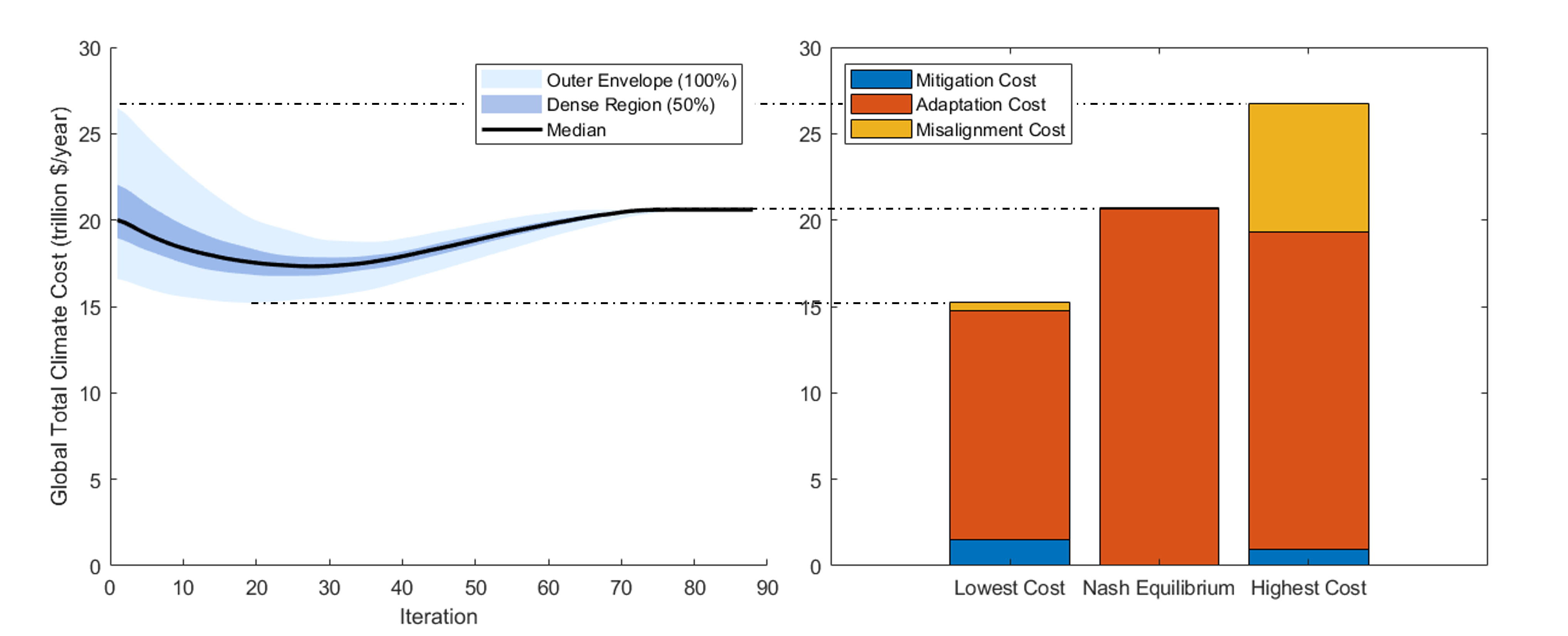}
    \caption{\textbf{Pure-strategy Nash equilibria under non-cooperative voluntary climate pledges.} The local ordinal dynamics converge to nearby, stable low-mitigation equilibria of the discretized game across the sampled initial conditions. The resulting emissions and mitigation trajectories are consistent with approximately 3\texorpdfstring{\(^\circ\)}{}C of global warming by 2100 and substantially delayed net-zero emissions. Although individual countries minimize their own costs, the corresponding global cost increases as insufficient mitigation raises long-run climate damages.}
    \label{fig:nash_eq}
\end{figure}

Applying the local ordinal dynamics to the trade-mediated game yields nearby low-mitigation equilibria of the discretized game, close to the baseline without policy-misalignment costs. In the numerical illustration, the resulting pathway corresponds to approximately 3°C warming by 2100 and global net-zero emissions around 2180 (Figure~\ref{fig:nash_eq}).

Strategic complementarity therefore does not by itself produce ambitious mitigation. Countries can remain aligned around low effort when each takes others’ actions as given; no country benefits from a unilateral upward deviation on the policy grid. Low mitigation and misalignment costs can consequently coexist with large climate burdens.

Section 5 extends the same game by allowing a country to commit before others respond. The country then evaluates additional mitigation together with the follower responses it induces, which may make a higher commitment privately beneficial.

\section{Climate Leadership}
\label{sec:sequential_climate_leadership}

Empirical studies document the international diffusion of climate pledges and policies~\citep{van_coppenolle_reframing_2023,linsenmeier_international_2022}, while theoretical work examines how technological spillovers and information signaling can make leadership privately beneficial~\citep{mideksa2025leadership}. We examine the incentives arising from trade-mediated policy alignment through a two-stage public-commitment extension of the same game. We first characterize profitable commitments and their economic determinants, then examine sequential commitments and the incentive to revise a commitment after followers have responded.

\begin{intuition}
At a simultaneous Nash equilibrium, no country benefits from changing its effort alone while other countries' efforts remain fixed. A country that can credibly commit before others respond faces a different comparison: it evaluates its commitment together with the subsequent equilibrium adjustment it induces. Under strategic complementarity, a higher commitment can induce greater mitigation by followers. Their response can make leadership privately beneficial, even though increasing effort without that response would not be. Under the conditions established below, at least one country has such a profitable commitment. Repeating this reasoning one country at a time, with full re-equilibration after each commitment, can create further leadership opportunities. However, once followers have responded, a leader may benefit from reducing its own effort if it treats their efforts as fixed and is allowed to revise its commitment. Leadership can therefore be privately rational when follower responses are anticipated, yet fragile to subsequent myopic revision.
\end{intuition}

\subsection{Two-Stage Commitment and Leadership Incentives}
\label{subsec:two_stage_commitment_game}

Maintain the supermodularity condition in \eqref{eq:supermodularity_condition} and the contractive best-response condition in \eqref{eq:contractive_best_response}. Let \(s^N\in[0,1]^n\) denote the unique pure-strategy Nash equilibrium of the simultaneous trade-mediated game \(\mathcal{G}\).

\begin{figure}[t]
    \centering
    \includegraphics[width=0.99\textwidth]{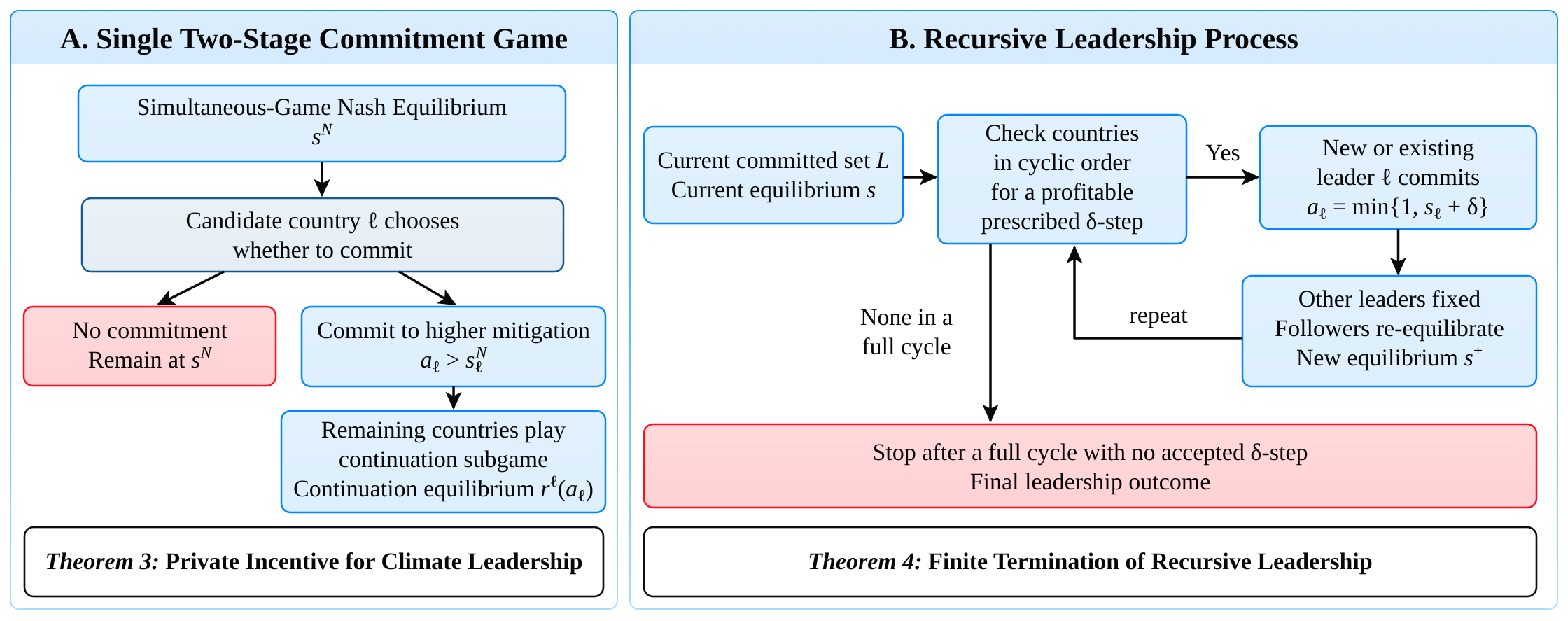}
    \caption{\textbf{Two-stage public commitment and recursive climate leadership.} Panel~(a): a candidate's public commitment is followed by a continuation equilibrium among the remaining countries. Theorem~\ref{thm:profitable_climate_leadership} establishes conditions under which a profitable higher commitment exists. Panel~(b): successive commitments are made one at a time, with earlier commitments held fixed and the remaining countries re-equilibrating between rounds. Finite termination under discrete upward commitment steps is addressed in Theorem~\ref{thm:finite_commitment_stabilization}.}
    \label{fig:two_stage_recursive_leadership}
\end{figure}

\begin{definition}[Candidate-specific two-stage public-commitment game]
\label{def:two_stage_commitment_game}
For each candidate country \(\ell\in N\), define the two-stage game \(\mathcal{G}^{\ell}\) with all model primitives common knowledge (Figure~\ref{fig:two_stage_recursive_leadership}(a)).
\begin{enumerate}
    \item \textbf{Players and objectives.} The players are the countries in \(N\), with candidate leader \(\ell\) and followers \(F_\ell:=N\setminus\{\ell\}\). Each country \(i\) minimizes its cost \(J_i\), defined in \eqref{eq:trade_mediated_game}, evaluated at the final mitigation profile. No separate cost is assigned to intermediate adjustment paths.
    \item \textbf{Stage 1: public commitment.} Country \(\ell\) chooses \(a_\ell\in A_\ell:=[s_\ell^N,1]\). The commitment is publicly observed and remains fixed throughout the continuation stage. Choosing \(a_\ell=s_\ell^N\) represents no additional commitment, while \(a_\ell>s_\ell^N\) represents a more ambitious commitment.
    \item \textbf{Stage 2: continuation game.} After observing \(a_\ell\), the followers simultaneously choose \(s_i\in[0,1]\), \(i\in F_\ell\), in the induced normal-form game \(\mathcal{G}_{F_\ell}(a_\ell)\). Denote its equilibrium response by \(r^\ell(a_\ell):=(r_i^\ell(a_\ell))_{i\in F_\ell}\), whose existence and uniqueness are established in Lemma~\ref{lem:well_defined_continuation}.
\end{enumerate}
Anticipating the continuation response, country \(\ell\) chooses its commitment to minimize the reduced cost
\begin{equation}
    V_\ell(a_\ell)
    :=
    J_\ell\!\left(a_\ell,r^\ell(a_\ell)\right).
    \label{eq:leader_reduced_cost}
\end{equation}
\end{definition}

Unlike a unilateral deviation holding the other countries' actions fixed, a change in commitment also changes the continuation equilibrium. Wherever \(J_\ell\) and \(r^\ell\) are differentiable, the chain rule applied to \eqref{eq:leader_reduced_cost} gives
\begin{equation}
    \begin{aligned}
        V_\ell'(a_\ell)
        &=
        \underbrace{
            \frac{\partial J_\ell}{\partial s_\ell}
            \!\left(a_\ell,r^\ell(a_\ell)\right)
        }_{\text{direct effect}}
        +
        \underbrace{
            \sum_{j\in F_\ell}
            \frac{\partial J_\ell}{\partial s_j}
            \!\left(a_\ell,r^\ell(a_\ell)\right)
            \frac{d r_j^\ell}{d a_\ell}(a_\ell)
        }_{\text{follower-response effect}}.
    \end{aligned}
    \label{eq:leader_reduced_cost_derivative}
\end{equation}

Equation \eqref{eq:leader_reduced_cost_derivative} separates the direct cost effect of changing the leader's effort from the cost change induced by follower adjustment. At the baseline commitment \(s_\ell^N<1\), the same expression applies with right derivatives whenever they exist. The commitment is binding over the policy-adjustment horizon represented by the continuation game, rather than necessarily being permanently irreversible.

\begin{lemma}[Well-defined continuation response]
\label{lem:well_defined_continuation}
The continuation game \(\mathcal{G}_{F_\ell}(a_\ell)\) is supermodular with a unique Nash equilibrium \(r^\ell(a_\ell)\). Its best-response map \(B_{F_\ell}^{a_\ell}\) is weakly increasing and \(\rho\)-contractive. The equilibrium response satisfies
\begin{equation}
    a_\ell'\geq a_\ell
    \quad\Longrightarrow\quad
    r^\ell(a_\ell')\geq r^\ell(a_\ell).
    \label{eq:unique_continuation_monotonicity}
\end{equation}
\end{lemma}

\begin{corollary}[Bound on follower responses]
\label{cor:continuation_lipschitz_bound}
The continuation response satisfies
\begin{equation}
    \left\|r^\ell(a_\ell')-r^\ell(a_\ell)\right\|_\infty
    \leq
    \rho\left|a_\ell'-a_\ell\right|,
    \qquad a_\ell,a_\ell'\in A_\ell.
    \label{eq:continuation_lipschitz_bound}
\end{equation}
\end{corollary}

Combining \eqref{eq:unique_continuation_monotonicity} and \eqref{eq:continuation_lipschitz_bound}, an upward commitment \(a_\ell'>a_\ell\) induces
\[
    0
    \leq
    r_j^\ell(a_\ell')-r_j^\ell(a_\ell)
    \leq
    \rho(a_\ell'-a_\ell)
    <
    a_\ell'-a_\ell,
    \qquad j\in F_\ell.
\]
Thus, each follower's increase in normalized mitigation effort is smaller than the leader's increase. A follower initially at or below the leader therefore cannot overtake it.

Continuity of \(J_\ell\) and \(r^\ell\) makes the reduced cost in \eqref{eq:leader_reduced_cost} continuous on the compact set \(A_\ell\). A minimizing commitment therefore exists and, together with the unique continuation equilibrium after every feasible commitment, defines a pure-strategy subgame-perfect equilibrium. At the baseline commitment, uniqueness gives
\[
    r^\ell(s_\ell^N)
    =
    s_{F_\ell}^N,
    \qquad
    V_\ell(s_\ell^N)
    =
    J_\ell(s^N),
\]
because \(s^N\) is a Nash equilibrium of the simultaneous game. Define country \(\ell\)'s profitable commitment set as
\begin{equation}
    \mathcal{C}_\ell
    :=
    \left\{
        a_\ell\in(s_\ell^N,1]:
        V_\ell(a_\ell)
        <
        V_\ell(s_\ell^N)
    \right\}.
    \label{eq:profitable_commitment_set}
\end{equation}

\begin{theorem}[Existence of a profitable climate commitment]
\label{thm:profitable_climate_leadership}
Suppose \(s^N\in(0,1)^n\) interior and \eqref{eq:supermodularity_condition} holds with strict inequality. For \(\ell\in\arg\max_{i\in N}s_i^N\),
\[
    \frac{d r_j^\ell}{d a_\ell}(s_\ell^N)>0
    \quad\text{for some }j\in F_\ell
    \quad\Longrightarrow\quad
    \mathcal{C}_\ell\neq\varnothing.
\]
\end{theorem}

\begin{proof}[Proof sketch]
The highest-effort country is at or above its trade-weighted benchmark, so \(m_\ell(s^N)\geq0\) and \(\phi_\ell'(m_\ell(s^N))\geq0\). Additional follower mitigation therefore lowers its climate burden and weakly reduces its misalignment cost, holding its own effort fixed. In particular, \(\partial J_\ell(s^N)/\partial s_j<0\) for every follower because \(x(s^N)>0\) and \(\Gamma_\ell'(x(s^N))>0\). As in an envelope argument, the interior Nash first-order condition makes the direct own-strategy effect vanish, leaving only the effects through followers' responses. Thus, \eqref{eq:leader_reduced_cost_derivative} gives
\[
    V_\ell'(s_\ell^N)
    =
    \sum_{j\in F_\ell}
    \frac{\partial J_\ell}{\partial s_j}(s^N)
    \frac{d r_j^\ell}{d a_\ell}(s_\ell^N)
    <0,
\]
since continuation monotonicity makes every response derivative nonnegative and at least one is strictly positive. Every sufficiently small feasible increase therefore lowers \(V_\ell\). The full proof is provided in Appendix~\ref{app:two_stage_commitment_game}.
\end{proof}

At an interior Nash equilibrium, the leader’s direct marginal costs and benefits balance. A commitment can nevertheless lower its cost through the follower responses it induces. The highest-effort condition supplies one sufficient case.

For any arbitrary candidate \(\ell\), continue at the interior equilibrium \(s^N\) and write \(x^N:=x(s^N)\). Applying \eqref{eq:leader_reduced_cost_derivative} and the Nash first-order condition gives the local leadership incentive
\begin{equation}
    \mathcal{I}_\ell
    :=
    -V_\ell'(s_\ell^N)
    =
    Y_\ell
    \sum_{j\in F_\ell}
    \frac{d r_j^\ell}{d a_\ell}(s_\ell^N)
    \left[
        e_j\Gamma_\ell'(x^N)
        +
        \kappa_\ell G_{\ell j}\phi_\ell'\!\bigl(m_\ell(s^N)\bigr)
    \right].
    \label{eq:leadership_incentive_index}
\end{equation}
Each term combines an induced follower response with its climate benefit and alignment benefit or loss to the leader. The index measures absolute marginal cost savings per unit increase in normalized commitment.

\begin{proposition}[Country-specific profitable commitment]
\label{prop:country_specific_profitable_commitment}
If \(\mathcal{I}_\ell>0\), then \(\mathcal{C}_\ell\neq\varnothing\). A sufficient condition for \(\mathcal{I}_\ell>0\) is
\[
    m_\ell(s^N)\geq0
    \quad\text{and}\quad
    \frac{d r_j^\ell}{d a_\ell}(s_\ell^N)>0
    \quad\text{for some }j\in F_\ell.
\]
\end{proposition}

\begin{proof}[Proof sketch]
Right-differentiability gives
\[
    V_\ell(s_\ell^N+\varepsilon)-V_\ell(s_\ell^N)
    =-\mathcal{I}_\ell\varepsilon+o(\varepsilon),
    \qquad\varepsilon\downarrow0.
\]
Thus \(\mathcal{I}_\ell>0\) makes every sufficiently small feasible increase profitable. Under the stated sufficient condition, \eqref{eq:unique_continuation_monotonicity} makes all follower responses nonnegative, with at least one strictly positive. Since \(e_j>0\) and \(\Gamma_\ell'(x^N)>0\), the induced climate benefit in \eqref{eq:leadership_incentive_index} is strictly positive. Moreover, \(m_\ell(s^N)\geq0\) implies \(\phi_\ell'(m_\ell(s^N))\geq0\), so the alignment contribution is nonnegative. Hence \(\mathcal{I}_\ell>0\). The full proof is given in Appendix~\ref{app:proof_country_specific_profitable_commitment}.
\end{proof}

The proposition replaces the highest-effort requirement with a comparison against the candidate's own trade-weighted benchmark. Even that comparison is only sufficient: when \(m_\ell(s^N)<0\), a commitment remains locally profitable if its induced climate benefit outweighs the alignment loss. If \(\mathcal{I}_\ell<0\), sufficiently small upward commitments raise cost; if \(\mathcal{I}_\ell=0\), first-order analysis is inconclusive. Neither case alone excludes profitable larger commitments.

\paragraph{Economic interpretation of leadership incentives.}

\begin{itemize}
\item \textbf{Economic scale and climate exposure.} A larger \(Y_\ell\) scales the absolute gain or loss from a given response, while a larger \(\Gamma_\ell'(x^N)\) increases the value of induced emissions reductions. Economic size magnifies an existing incentive; its sign depends on the net value of follower responses.

\item \textbf{Outward influence and follower responsiveness.} The response \(dr_j^\ell/da_\ell\) captures how strongly the leader affects follower \(j\), including indirect effects through other followers. The weight \(G_{j\ell}\) describes the leader's importance in that follower's benchmark. Follower sensitivity to misalignment and mitigation-cost curvature further shape responsiveness. A stronger response increases the leadership incentive when the combined climate and alignment benefit in \eqref{eq:leadership_incentive_index} is positive.

\item \textbf{Follower emissions and mitigation costs.} Through \(e_j\), the same increase in effort generates a larger climate benefit when induced in a high-emitting follower. The leader's own emissions and mitigation costs affect its Nash effort and the cost of sustaining a larger commitment.
\end{itemize}

These are conditional interpretations of the decomposition, not unconditional comparative statics: changing a parameter also changes the equilibrium at which the index is evaluated. In particular, the local advantage of committing above the Nash baseline must be distinguished from the level of ambition a country can sustain.

\paragraph{Inward sensitivity and the cost of maintaining ambition.}
Outward influence \(G_{j\ell}\) and inward exposure \(G_{\ell j}\) play different roles. For a country above its trade-weighted benchmark, increasing its own effort raises misalignment costs, whereas increasing a partner's effort reduces those costs with its own action held fixed:
\[
    \frac{\partial h_\ell}{\partial s_\ell}
    =Y_\ell\kappa_\ell\phi_\ell'(m_\ell)\geq0,
    \qquad
    \frac{\partial h_\ell}{\partial s_j}
    =-Y_\ell\kappa_\ell G_{\ell j}\phi_\ell'(m_\ell)\leq0.
\]
The alignment benefit in \eqref{eq:leadership_incentive_index} is the relief provided by followers’ responses. By \eqref{eq:continuation_lipschitz_bound}, however, their contribution to the leader’s benchmark grows more slowly than the leader’s own effort:
\[
    0\leq
    \sum_{j\in F_\ell}G_{\ell j}\frac{d r_j^\ell}{d a_\ell}(a_\ell)
    \leq\rho<1.
\]
Thus followers raise the leader's weighted benchmark by less than the leader raises its own effort. The gap widens along the commitment path; follower responses at most partially offset the additional misalignment cost relative to holding their actions fixed.

At a fixed commitment \(a_\ell\), changing only \(\kappa_\ell\) leaves follower behavior unchanged. At a differentiable continuation point with \(m_\ell(a_\ell,r^\ell(a_\ell))\geq0\),
\begin{equation}
    \frac{\partial V_\ell'(a_\ell)}{\partial\kappa_\ell}
    =
    Y_\ell\phi_\ell'\!\bigl(m_\ell(a_\ell,r^\ell(a_\ell))\bigr)
    \left[
        1-
        \sum_{j\in F_\ell}G_{\ell j}
        \frac{d r_j^\ell}{d a_\ell}(a_\ell)
    \right]
    \geq0.
    \label{eq:leader_inward_sensitivity}
\end{equation}
Equation~\eqref{eq:leader_inward_sensitivity} shows that, with follower primitives fixed, reducing \(\kappa_\ell\) weakly lowers the marginal cost of strengthening a commitment above the benchmark. Outward influence helps induce mitigation, whereas inward sensitivity makes maintaining ambition costly. These channels may depend on the same trading relationships.

\paragraph{Implications for climate leadership and trade policy.}
The decomposition links leadership incentives to climate exposure and influence over responsive, high-emitting partners. The European Union, United States, and China provide relevant examples as major trading economies~\citep{eurostat_international_trade_2026}; their commitments are examined numerically in Section~\ref{subsec:net-zero-leadership}.


Trade integration can strengthen both outward influence and inward exposure. Reducing the cost of remaining ahead of partners may help sustain ambition, but weakening trade links can also reduce the mitigation a leader induces. Carbon border adjustments offer a possible response to this tension by protecting domestic ambition while encouraging foreign producers to decarbonize~\citep{eu_cbam_2023}. Their effects depend on how they jointly change exposure and follower incentives; these policy responses are not endogenized here.

\subsection{Sequential Commitment Protocol}
\label{subsec:iterated_commitments}

\begin{definition}[One-at-a-time commitment protocol]
\label{def:commitment_protocol}
Starting from \(s^0=s^N\) with no fixed commitments, countries receive commitment opportunities in a fixed cyclic order. At round \(q\), the selected country \(\ell\) may become a new leader or strengthen an existing commitment. It proposes \(a\in(s_\ell^q,1]\), while all other commitments remain fixed. The proposal is accepted if and only if it lowers country \(\ell\)'s cost relative to \(J_\ell(s^q)\) after the remaining uncommitted countries re-equilibrate. Upon acceptance, \(\ell\)'s new action becomes fixed and this continuation equilibrium determines \(s^{q+1}\) before the next opportunity; otherwise, \(s^{q+1}=s^q\). Each decision anticipates only the immediate continuation equilibrium, not future commitments.
\end{definition}

At a given round, write \(s=s^q\) and suppress round indices on the continuation quantities. Let \(r^\ell(a)\) denote the resulting actions of all other countries: existing leaders retain their commitments, while the remaining uncommitted countries play their unique continuation equilibrium. The restriction argument in Lemma~\ref{lem:well_defined_continuation} continues to apply, and the reduced cost becomes
\[
    V_\ell(a):=J_\ell\!\left(a,r^\ell(a)\right),
    \qquad
    V_\ell(s_\ell)=J_\ell(s).
\]
For the following local comparison, suppose \(s_\ell<1\) and \(r^\ell\) is right-differentiable at \(s_\ell\). The chain-rule decomposition in \eqref{eq:leader_reduced_cost_derivative} gives
\begin{equation}
    \begin{aligned}
        V_\ell'(s_\ell)
        &=
        \underbrace{\frac{\partial J_\ell}{\partial s_\ell}(s)}_{D_\ell}
        +
        \underbrace{
            \sum_{j\neq\ell}
            \frac{\partial J_\ell}{\partial s_j}(s)
            (r_j^\ell)'(s_\ell)
        }_{-H_\ell}
        \\
        &=D_\ell-H_\ell.
    \end{aligned}
    \label{eq:stagewise_commitment_derivative}
\end{equation}
Here \(D_\ell\) is the direct marginal change in total cost, and \(H_\ell\) is the cost saving induced by follower responses. Other leaders contribute zero to the sum because their commitments remain fixed. Neither term is assumed to be nonnegative.

\begin{corollary}[Further profitable commitment]
\label{cor:stagewise_profitable_commitment}
If \(H_\ell>D_\ell\), then \(V_\ell(a)<V_\ell(s_\ell)\) for some \(a\in(s_\ell,1]\).
\end{corollary}

\begin{proof}
Equation~\eqref{eq:stagewise_commitment_derivative} gives \(V_\ell'(s_\ell)<0\). Right-differentiability and \(s_\ell<1\) imply that every sufficiently small feasible increase strictly lowers \(V_\ell\).
\end{proof}

For an uncommitted country at an interior best response, \(D_\ell=0\). If it is at or above its trade-weighted benchmark and induces a strictly positive local response from a remaining follower, then \(H_\ell>0\), recovering the sufficient condition in Proposition~\ref{prop:country_specific_profitable_commitment}. For an existing leader, \(D_\ell\) need not vanish, and every accepted increase must improve on its current commitment. The relevant reduced-cost function changes whenever another country makes or revises a commitment.

\paragraph{Discrete commitment steps.}
We now restrict commitment opportunities to the fixed positive increment \(\delta\) used in Section~\ref{sec:zo-supermodular}. Each proposal is assessed by its full reduced-cost change; Corollary~\ref{cor:stagewise_profitable_commitment} alone does not determine whether this finite step is profitable. The restriction applies to commitments, while followers retain continuous strategy choices.

\begin{definition}[One-at-a-time \(\delta\)-commitment protocol]
\label{def:delta_commitment_protocol}
Under Definition~\ref{def:commitment_protocol}, each selected country tests only
\begin{equation}
    a_\ell^+:=\min\{1,s_\ell+\delta\}.
    \label{eq:one_step_commitment}
\end{equation}
It accepts the step exactly when \(V_\ell(a_\ell^+)<V_\ell(s_\ell)\). The protocol stops after one complete cycle with no accepted commitment.
\end{definition}

\begin{theorem}[Finite commitment stabilization]
\label{thm:finite_commitment_stabilization}
The profiles generated by Definition~\ref{def:commitment_protocol} satisfy \(s^{q+1}\geq s^q\). The \(\delta\)-commitment protocol terminates in finitely many opportunities with no profitable prescribed step, and its number \(M_\delta\) of accepted updates satisfies
\begin{equation}
    M_\delta
    \leq
    \sum_{\ell\in N}
    \left\lceil\frac{1-s_\ell^N}{\delta}\right\rceil.
    \label{eq:commitment_update_bound}
\end{equation}
\end{theorem}

\begin{proof}
Fixing the selected country at its current action reproduces the current equilibrium among the remaining uncommitted countries. Raising that action weakly increases their continuation equilibrium by Lemma~\ref{lem:well_defined_continuation}, while other leaders' commitments remain unchanged. Thus every accepted proposal gives \(s^{q+1}\geq s^q\), and rejected proposals leave the profile unchanged. This applies equally to new and existing leaders.

Under the \(\delta\)-commitment protocol, each accepted update raises the selected country's action by \(\delta\), except possibly for its final truncated increase to one. Any increase before its first commitment, while it is still a follower, only reduces its remaining upward range. Country \(\ell\) can therefore accept at most \(\lceil(1-s_\ell^N)/\delta\rceil\) updates, yielding \eqref{eq:commitment_update_bound}. Every complete cycle before termination contains an accepted update, so only finitely many such cycles can occur. During the terminating cycle, the state does not change and every country rejects its prescribed step at that same state.
\end{proof}

Writing \(Q\) for the terminal round, the stopping condition is
\[
    V_\ell\!\left(\min\{1,s_\ell^Q+\delta\}\right)
    \geq
    V_\ell(s_\ell^Q),
    \qquad \ell\in N,
\]
where each \(V_\ell\) is evaluated with the terminal commitments of the other leaders held fixed. The resulting \emph{leadership-induced mitigation expansion} is \(\Delta:=s^Q-s^N\geq0\).

\begin{remark}[Scope of stabilization]
Without a fixed positive step, the bounded, nondecreasing commitment path converges but need not terminate. The stopping test excludes only the prescribed upward steps, not smaller or larger changes, downward revisions, or coordinated deviations; the terminal profile may depend on the opportunity order. The bound counts accepted commitments rather than calendar time or follower adjustments, and need not remain uniform as \(\delta\to0\).
\end{remark}

\subsection{Network Amplification under Net-Zero Leadership}
\label{subsec:net-zero-leadership}

We impose selected observed net-zero commitments and compute the continuation equilibrium of the remaining countries using the benchmark quadratic misalignment specification. We examine mitigation amplification, private benefits to committed economies, and correspondence with observed pledge patterns. Throughout these numerical illustrations, temperature and emissions magnitudes are illustrative because the misalignment cost is not empirically calibrated.

\begin{figure}[H]
    \centering
    \includegraphics[width=0.95\textwidth]{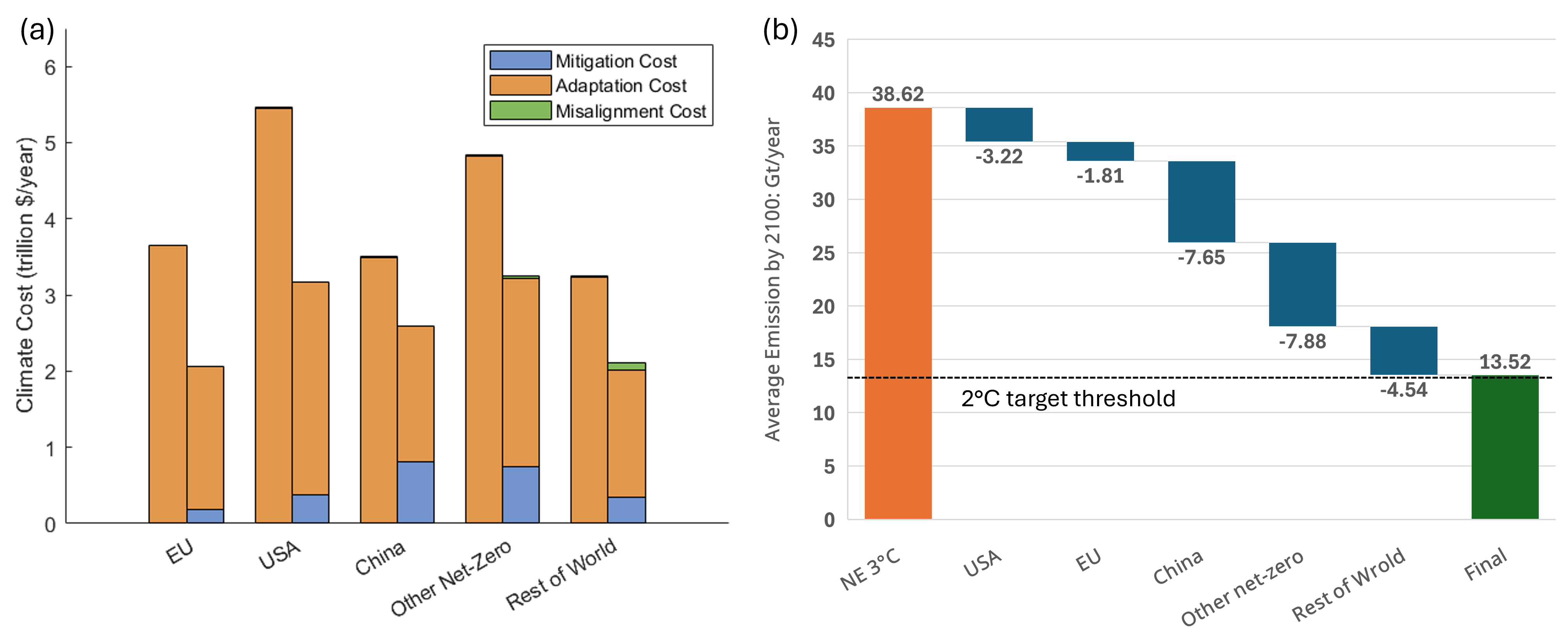}

    \vspace{0.5em}

    \includegraphics[width=0.95\textwidth]{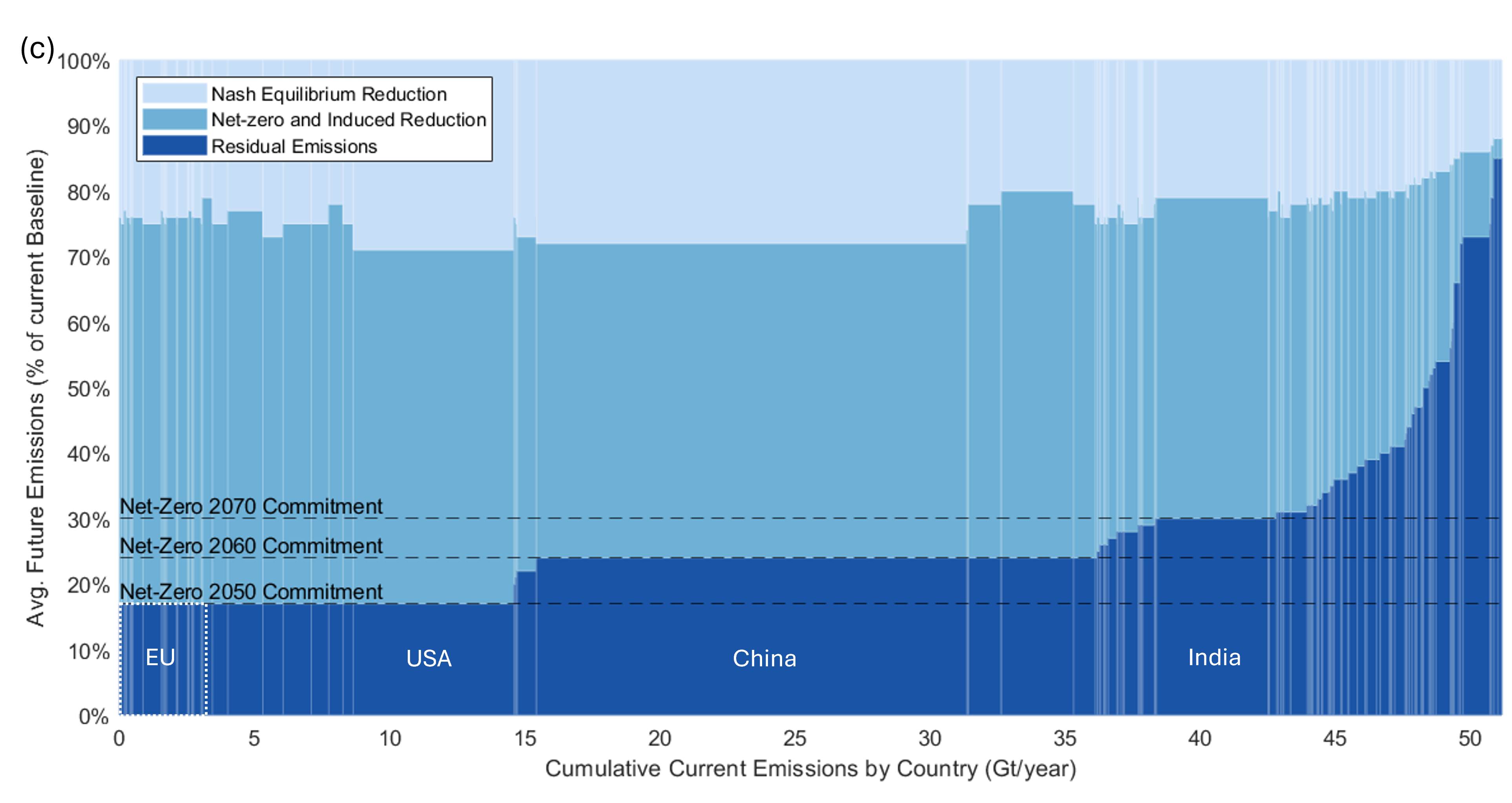}
    \caption{\textbf{Costs and mitigation under imposed net-zero commitments.} Panel (a) compares total costs and their components under the simultaneous Nash benchmark and the continuation equilibrium with the specified commitments fixed. Panel (b) decomposes the change in aggregate residual emissions between these outcomes by economy group, distinguishing countries with imposed commitments from the remaining countries. Panel (c) reports country-level baseline abatement, additional abatement, and residual emissions; bar widths represent baseline emissions. The horizontal reference lines indicate the strategy thresholds associated with the listed net-zero target categories.}
    \label{fig:leaders}
\end{figure}

Figure~\ref{fig:leaders} shows that fixed commitments by major economies induce additional mitigation among the remaining countries, so the total emissions reduction exceeds the committed economies’ direct contribution. Under the benchmark specification, this amplification shifts the outcome toward a 2°C pathway.

After accounting for follower responses, commitments resembling the European Union and United States net-zero targets for 2050 and China’s target for 2060~\citep{eu_climate_law_2021,us_long_term_strategy_2021,china_carbon_guidance_2021} lower the committing economy’s total cost relative to the simultaneous Nash benchmark. These results illustrate how induced follower mitigation can make ambitious commitments privately beneficial.

We also examine whether the continuation equilibrium reproduces pledge categories that were not imposed as model inputs. We withhold a subset of observed commitments and compare the resulting classifications with observed pledge patterns (Table~\ref{tab:net_zero_categories}).

Among the withheld commitments, the model places Switzerland, Norway, and Iceland in the 2050 category and produces a similar classification for Mexico, consistent with recent policy developments~\citep{dlouhy_mexico_2024}. It associates several ASEAN and Latin American economies with later targets, while economies with weaker trade integration or more limited mitigation capacity are less likely to fall into near-term pledge categories. These results provide qualitative correspondence with observed patterns.

\begin{table}[H]
    \centering
    \caption{Net-zero pledge categories and economy groupings}
    \label{tab:net_zero_categories}
    \begin{tabular}{%
        l
        | >{\raggedright\arraybackslash}p{6cm}
          >{\raggedright\arraybackslash}p{6cm}
    }
    \toprule
    \textbf{Pledge Category} & \textbf{Model Imposed Pledges} & \textbf{Model Implied Classifications} \\
    \midrule
    Net-Zero 2050 & USA, EU, UK, Japan, Canada, Australia, South Korea, Brazil, Argentina, South Africa & Norway, Greenland, Iceland, Switzerland, Mexico \\
    \midrule
    Net-Zero 2060 & China, Indonesia, Russia, Saudi Arabia & Most ASEAN and Latin American countries, Israel, New Zealand \\
    \midrule
    Net-Zero 2070 & India & Qatar, Turkey, most former Soviet Union nations \\
    \midrule
    Lack of Commitment & N/A & Iran, most African countries \\
    \bottomrule
    \end{tabular}
\end{table}

\subsection{Commitment Fragility and Reversal}
\label{subsec:myopic_defection}

To examine commitment fragility, we consider an ex-post relaxation of the binding-commitment assumption. After followers reach the continuation equilibrium, the leader is unexpectedly allowed to revise its effort. The leader optimizes myopically, taking the other countries’ efforts as fixed without anticipating further adjustments induced by its revision. This revision opportunity was not anticipated in the initial commitment game.

For a commitment \(a>s_\ell^N\) with follower response \(r^\ell(a)\), define the leader's myopic best response as
\[
\widehat{a}:=b_\ell\!\bigl(r^\ell(a)\bigr).
\]

\begin{theorem}[Ex-post incentive to reverse a commitment]
\label{thm:myopic_defection}
Any fixed commitment \(a>s_\ell^N\) admits a profitable downward myopic revision satisfying
\begin{equation}
s_\ell^N
\leq
\widehat{a}
\leq
s_\ell^N+\rho^2\bigl(a-s_\ell^N\bigr)
<
a.
\label{eq:myopic_defection_bound}
\end{equation}
Moreover,
\[
J_\ell\!\bigl(\widehat{a},r^\ell(a)\bigr)
<
J_\ell\!\bigl(a,r^\ell(a)\bigr).
\]
\end{theorem}

\begin{proof}[Proof sketch]
Since \(r^\ell(s_\ell^N)=s_{F_\ell}^N\), Corollary~\ref{cor:continuation_lipschitz_bound} gives
\[
\left\|r^\ell(a)-s_{F_\ell}^N\right\|_\infty
\leq
\rho\bigl(a-s_\ell^N\bigr).
\]
Applying the contractive best-response condition once more to country \(\ell\)'s best response yields
\[
\left|\widehat{a}-s_\ell^N\right|
\leq
\rho
\left\|r^\ell(a)-s_{F_\ell}^N\right\|_\infty
\leq
\rho^2\bigl(a-s_\ell^N\bigr).
\]
Monotonicity of best responses implies \(\widehat{a}\geq s_\ell^N\), while \(\rho<1\) gives \(\widehat{a}<a\). Hence \eqref{eq:myopic_defection_bound} follows. Since \(\widehat{a}\) is the unique best response to \(r^\ell(a)\), revising from \(a\) to \(\widehat{a}\) strictly lowers country \(\ell\)'s cost. The full proof is provided in Appendix~\ref{app:proof_myopic_defection}.
\end{proof}

Theorem~\ref{thm:myopic_defection} highlights the distinction between the ex-ante commitment decision and ex-post reoptimization. When making the original commitment, country \(\ell\) internalizes the continuation response \(r^\ell(a)\). Once that response has occurred, myopic reoptimization instead holds it fixed and favors a lower strategy. The bound in \eqref{eq:myopic_defection_bound} also shows that the higher mitigation maintained by the followers keeps the revised action weakly above the original Nash strategy, so revision will impact the climate outcome but need not completely undo the effect of leadership.

The theorem concerns the single-leader continuation. For profiles with several fixed commitments, we evaluate reversal incentives directly in the numerical stress tests below. The result identifies an incentive conditional on relaxation; actual revision may additionally depend on enforcement, political institutions, or reputational consequences.

\subsubsection{Commitment-Reversal Stress Test}
\label{subsubsec:defection-risk}

Starting from a leadership-induced outcome, we reopen one country’s commitment, compute its myopic best response while holding other strategies fixed, and then allow the remaining strategic countries to re-equilibrate. Reversal incentives are evaluated at the current profile, which may contain several fixed commitments.

\begin{figure}[H]
    \centering
    \includegraphics[width=0.99\textwidth]{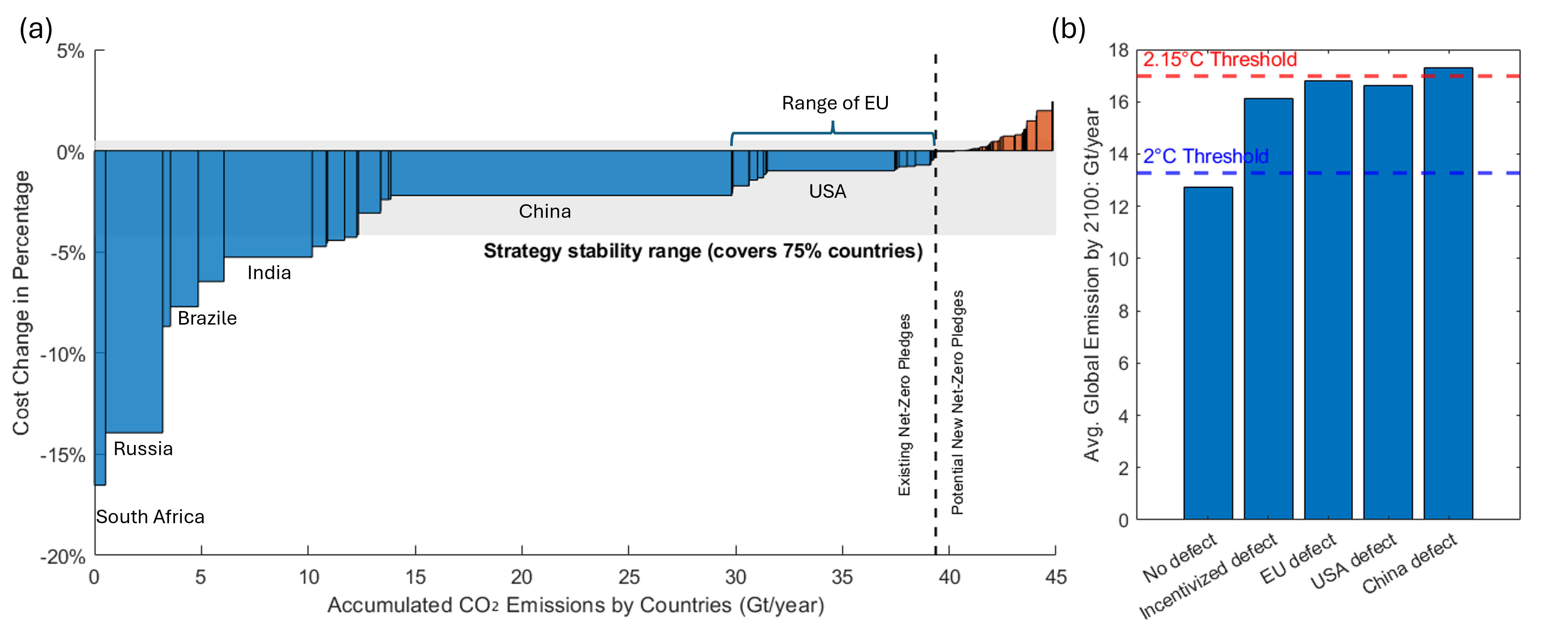}
    \caption{\textbf{Myopic incentives to reverse net-zero commitments and resulting emissions.} Panel (a) reports unilateral total-cost changes with other economies' strategies fixed. Negative bars show savings when committed economies replace their pledges with myopic best responses; positive bars show costs of adopting net-zero pledges for uncommitted economies. The 75th percentile of reversal-related savings marks the threshold for relatively strong reversal pressure. Panel (b) reports emissions after selected commitment reversals and subsequent re-equilibration of the remaining strategic economies. These stress tests assume unanticipated revision; quantitative outcomes are illustrative and depend on the benchmark misalignment-cost specification.}
    \label{fig:defect}
\end{figure}

Figure~\ref{fig:defect} shows substantial variation in reversal pressure. Several major committed economies exhibit relatively modest cost savings from reversal, while a smaller set faces stronger incentives. The higher mitigation maintained by economically connected countries can limit the initial downward revision. Subsequent re-equilibration, however, can lower the benchmarks faced by other countries and transmit the reduction in ambition through the network.

Under the benchmark specification, revising a major commitment by the European Union, the United States, or China is associated with an illustrative warming increase of approximately 0.15°C relative to the leadership scenario.

\subsubsection{Sensitivity to Trade-Mediated Influence}
\label{subsubsec:trade_perturbation}

\begin{figure}[H]
    \centering
    \includegraphics[width=0.99\textwidth]{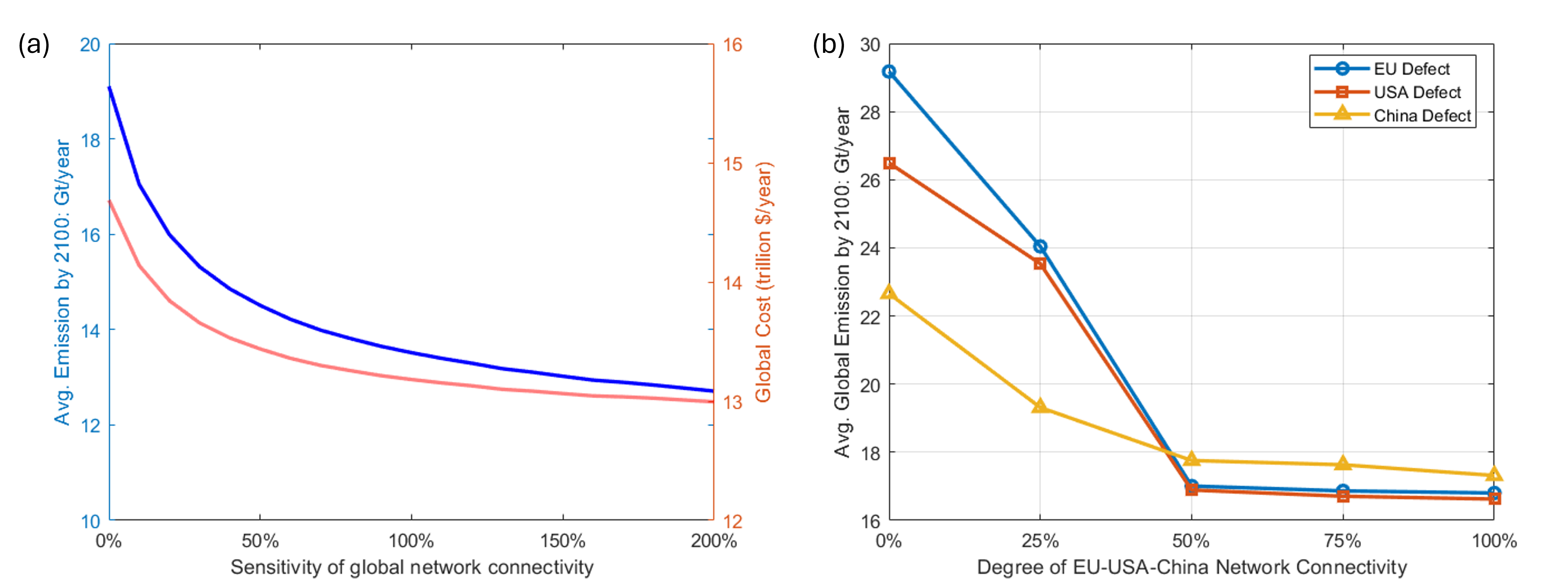}
    \caption{\textbf{Sensitivity of the leadership-induced outcome and reversal stress test to trade-mediated influence.} Panel (a) reports climate outcomes as the common misalignment-sensitivity multiplier \(\lambda\) varies from \(0\) to \(2\), with \(\lambda=1\) representing the baseline. Panel (b) reports the consequences of progressively weakening selected bilateral influence weights among the European Union, the United States, and China while renormalizing each affected row of \(G\). The scenarios condition on the specified commitment and reversal sequence rather than solving a multistage game in which that sequence is anticipated endogenously.}
    \label{fig:trade}
\end{figure}

The consequences of an exogenous commitment reversal depend critically on the network through which earlier commitments influence subsequent decisions. As shown in Figure~\ref{fig:trade}, we examine how the leadership-induced outcome and the reversal stress test change when the strength or structure of trade-mediated influence is perturbed. Panel (a) varies the common misalignment-sensitivity multiplier \(\lambda\) through \(\kappa_i(\lambda)=\lambda\kappa_i\), where \(\lambda=1\) represents the baseline calibration. Panel (b) progressively weakens selected bilateral influence weights among the European Union, the United States, and China and proportionally renormalizes the remaining weights in each affected row, preserving \(G_{ii}=0\) and \(\sum_{j\in N}G_{ij}=1\).

Panel (a) shows that stronger sensitivity to misalignment raises follower mitigation in the reported scenarios. For countries below their trade-weighted benchmark, stronger sensitivity increases the cost of falling behind. Weakening this sensitivity consequently reduces the continuation response and increases aggregate emissions.

Panel (b) shows that the composition of network exposure also affects resilience to reversal. Weakening the selected links among the European Union, the United States, and China shifts exposure toward other partners and reduces the transmission of ambitious commitments among these economies. Under the specified reversal sequence, sufficiently large perturbations allow the initial revision to propagate into a substantially higher-emissions outcome. In the benchmark illustration, weakening these core connections by more than approximately 50\% is associated with pathways of roughly 2.5–2.6\texorpdfstring{\(^\circ\)}{}C.

\subsection{Scope and Interpretation}

The leadership analysis uses a stylized framework to isolate the economic incentives underlying commitment, subsequent policy responses, and reversal. One-at-a-time commitments, specified decision horizons, and the assumed continuation behavior make these incentives transparent and allow us to characterize when sequential commitments terminate. These simplifications provide an explanation of how leadership and reversal can each be individually rational under different decision conditions.

The framework is not intended to predict or reproduce the timing, ordering, or magnitude of real-world commitments and withdrawals. Countries may announce overlapping commitments, choose different adjustment sizes, and respond to changing political and economic conditions. The sequential protocol specifies how commitment opportunities arise rather than explaining that process endogenously. Its termination result therefore concerns the stated protocol, not a general prediction that international climate policy converges. Similarly, the commitment and reversal analyses consider different decision horizons: the former anticipates follower responses, whereas the latter evaluates revision with followers' actions held fixed. They do not explain when or why a country changes its decision horizon. Endogenizing commitment timing, sequencing, and decision horizons would be necessary to move toward a predictive account of international policy trajectories.

\section{Discussion}
\subsection{A Unified Strategic Explanation of International Climate Behavior}
\label{subsec:unified_climate_behavior}

The framework connects game-theoretic properties to distinct features of international climate behavior. With domestic mitigation costs and shared climate burdens, the baseline game generates free-riding and strategic substitution: greater mitigation elsewhere weakly reduces a country's optimal effort. Under the exact potential-game condition of common climate-damage curvature, the GDP-normalized game admits a common potential. Strictly convex mitigation costs make this potential strictly convex, yielding a unique equilibrium, while unilateral cost reductions decrease the same potential. This structure explains how low mitigation can persist alongside orderly decentralized adjustment under stable fundamentals.

Trade-mediated policy misalignment changes both the direction and structure of these interactions. Asymmetric bilateral influence generally breaks the baseline's potential structure, while alignment incentives that dominate the substitutive effect of climate damages make the game supermodular. Mitigation efforts then become strategic complements: stronger commitments by influential economies encourage connected countries to increase their own ambition. Supermodularity provides a mechanism for policy diffusion, while the trade network determines the strength and reach of follower responses.

Strategic complementarity explains how countries respond, but not why one would voluntarily lead. The extensive-form extension of the same game allows a country to make a binding public commitment before others play the induced continuation game. By anticipating their responses, the leader can benefit from additional mitigation that lowers its total cost relative to the simultaneous Nash benchmark. Under the stated conditions, the model establishes a profitable first-mover opportunity, identifies the economic and network characteristics shaping leadership incentives, and shows how subsequent re-equilibration can create further opportunities. Leadership can therefore emerge from private incentives and propagate sequentially through the network.

Commitment fragility follows from the distinction between anticipating follower responses and treating their realized actions as fixed. A country may benefit from its initial commitment yet prefer to revise it downward if the commitment is relaxed and it reoptimizes myopically. Leadership is therefore not automatically self-enforcing. The trade network shapes both the gains from leadership and the consequences of reversal: mitigation maintained by followers can limit the leader's initial downward revision, while subsequent re-equilibration can transmit that revision more widely.

The numerical illustrations support this unified account through patterns of low noncooperative ambition, mitigation amplification, pledge diffusion, and reversal incentives. Quantitative temperature outcomes remain conditional on the benchmark specification of network-mediated misalignment costs.

\subsection{Policy Implications}

Climate mitigation is a global public good, but the cooperation it requires can be supported by countries' own incentives. The analysis identifies three connected foundations for sustaining this cooperation:

\begin{enumerate}
\item \textbf{Firm commitments by leaders.} Commitments must remain credible long enough to induce follower mitigation and preserve the benefits generated by that response.
\item \textbf{Farsighted decision-making.} Countries should evaluate policies by accounting for subsequent responses and longer-term climate consequences, rather than optimizing against other countries' current actions alone.
\item \textbf{Strong international connections.} Trade and other economic relationships transmit alignment incentives, amplify the effects of leadership, and help sustain mitigation across countries.
\end{enumerate}

These principles give an incentive-based foundation to familiar calls to honor climate pledges, cooperate internationally, and pursue longer-term collective benefits. Ambitious leadership can lower a country's own total cost, while following that leadership can be individually rational for its partners. Cooperation can therefore advance both national interests and the global climate objective.

Conversely, defection, myopic optimization, and trade wars that destabilize international economic connections undermine these foundations. They weaken the incentives supporting cooperation and can turn decisions that appear attractive in isolation into collectively damaging outcomes. Private gains calculated with other countries' actions held fixed must therefore be re-evaluated against the cooperation they may erode and the climate consequences of subsequent responses.

Making these consequences widely understood is itself part of this work's ambition. Seemingly irrational policies may reflect an incomplete understanding of the responses they trigger. By making those strategic consequences explicit and communicating them beyond the model, this work aims to improve policy decisions, strengthen cooperation, and help induce better global climate outcomes.

\subsection{Future Directions}

A first extension is to examine utility sharing from a cooperative-game perspective. Transfers or negotiated allocations of the gains from joint mitigation could make cooperation attractive to countries with weaker unilateral incentives. Such an extension would address how the benefits and costs of leadership can be shared to sustain participation and coalition stability.

A second extension is to incorporate possible commitment revision into leaders' and followers' initial strategies. Countries would then anticipate future reversals when deciding whether to commit and how strongly to respond. This would connect commitment credibility, follower behavior, and the initial incentive to lead within a dynamic game, allowing the formation and durability of cooperation to be examined jointly.

\section{Data and Code Availability}\label{sec:data_code}

The influence matrix \(G\) is constructed from 2023 bilateral merchandise trade flows in the IMF's International Trade in Goods Statistics database, using the indicators ``Export of goods, Free on board (FOB), US dollar'' and ``Import of goods, Free on board (FOB), US dollar.''

GDP \(Y_i\) comes from the IMF's World Economic Outlook database, using ``Gross domestic product (GDP), Current prices, US dollar''~\cite{imf_imf_2025}. Network sensitivity \(\kappa_i\) is derived from each economy's merchandise exports plus imports relative to GDP. Baseline greenhouse gas emissions \(e_i\) are economy-level observations for 2023 from EDGAR~\cite{edgar_edgar_2025}.

Emissions are assumed to decline linearly from baseline to each pledged target and remain there through 2100. Each pathway is mapped to \(s_i\) by its fractional reduction in cumulative emissions relative to constant baseline emissions, with \(s_i=0\) denoting constant emissions and \(s_i=1\) zero emissions throughout. Climate outcomes are evaluated for 2100 and depend on this pathway assumption; alternative trajectories satisfying the same dated pledge can yield different cumulative emissions.

Code for processing source data, constructing model inputs, and reproducing the simulations and figures is publicly available in the \href{https://github.com/ZhiyuanF/Climate_Network_Game}{GitHub repository}.

\bibliographystyle{plainnat}
\bibliography{Climate_change_network_game_bib_20260819}

\appendix

\section{Proofs for the Baseline Climate Game}
\label{app:baseline_climate_game}

For the derivative-based arguments below, assume that \(c_i\) is continuously differentiable and \(\Gamma_i\) is twice continuously differentiable on their respective domains.

\subsection{Proof of Proposition~\ref{prop:free_riding}}
\label{app:proof_free_riding}

For fixed \(s_{-i}\), the baseline cost in \eqref{eq:total_cost} is continuous and strictly convex in \(s_i\): the mitigation term is strictly convex, and the climate-burden term is convex. Hence country \(i\) has a unique best response on \([0,1]\). For \(j\neq i\),
\[
    \frac{\partial^2 J_i(s)}{\partial s_i\,\partial s_j}
    =
    Y_i e_i e_j\Gamma_i''\!\bigl(x(s)\bigr)
    \geq0,
\]
so \(J_i\) has increasing differences in \((s_i,s_j)\).

Fix \(s_{-i,-j}\), take \(s_j'\geq s_j\), and write
\[
    a=\operatorname{BR}_i(s_j,s_{-i,-j}),
    \qquad
    b=\operatorname{BR}_i(s_j',s_{-i,-j}).
\]
If \(b>a\), optimality of \(b\), increasing differences, and uniqueness of \(a\) imply
\[
    \begin{aligned}
        0
        &\geq J_i(b,s_j',s_{-i,-j})-J_i(a,s_j',s_{-i,-j})
        \\
        &\geq J_i(b,s_j,s_{-i,-j})-J_i(a,s_j,s_{-i,-j})
        >0,
    \end{aligned}
\]
a contradiction. Therefore \(b\leq a\), so country \(i\)'s best response is weakly decreasing in every other country's mitigation effort.

\subsection{Proof of Proposition~\ref{prop:potential_structure}}
\label{app:proof_potential_structure}

Since \(Y_i>0\), the normalization \(\widetilde{J}_i=J_i/Y_i\) leaves all best responses and Nash equilibria unchanged. For \(i\neq j\),
\[
    \frac{\partial^2\widetilde{J}_i(s)}{\partial s_i\,\partial s_j}
    =
    e_i e_j\Gamma_i''\!\bigl(x(s)\bigr).
\]
Under \(0\leq\Gamma_i''(x)\leq\varepsilon\) for every country and every feasible \(x\), it follows that
\[
    \begin{aligned}
        \left|
            \frac{\partial^2\widetilde{J}_i(s)}{\partial s_i\,\partial s_j}
            -
            \frac{\partial^2\widetilde{J}_j(s)}{\partial s_j\,\partial s_i}
        \right|
        &=
        e_i e_j
        \left|
            \Gamma_i''\!\bigl(x(s)\bigr)
            -
            \Gamma_j''\!\bigl(x(s)\bigr)
        \right|
        \\
        &\leq e_i e_j\varepsilon.
    \end{aligned}
\]
This establishes the claimed bound on cross-partial asymmetry.

Now impose the common-curvature condition in \eqref{eq:common_damage_curvature}. The differences between the damage functions are affine on the feasible emissions interval, so there exist a common convex function \(\Gamma\) and constants \(a_i,b_i\) such that
\[
    \Gamma_i(x)=\Gamma(x)+a_i x+b_i,
    \qquad i\in N.
\]
For the potential \(\Phi\) defined in \eqref{eq:general_exact_potential},
\[
    \frac{\partial\Phi(s)}{\partial s_i}
    =
    \frac{e_i}{Y_i}c_i'(s_i)
    -e_i\left[\Gamma'\!\bigl(x(s)\bigr)+a_i\right]
    =
    \frac{\partial\widetilde{J}_i(s)}{\partial s_i}.
\]
Integrating along any unilateral deviation gives
\[
    \Phi(t_i,s_{-i})-\Phi(s_i,s_{-i})
    =
    \widetilde{J}_i(t_i,s_{-i})-\widetilde{J}_i(s_i,s_{-i}),
    \qquad s_i,t_i\in[0,1].
\]
Thus \(\Phi\) is an exact potential for the normalized game. If every \(\Gamma_i\) is linear, then \(\Gamma_i''=0\), so the common-curvature condition holds even when the linear damage coefficients differ across countries.

\subsection{Strict Convexity and Uniqueness under the Exact Potential Condition}
\label{app:potential_uniqueness}

Under \eqref{eq:common_damage_curvature}, the potential in \eqref{eq:general_exact_potential} is strictly convex: \(\sum_{i\in N}(e_i/Y_i)c_i(s_i)\) is strictly convex, the terms involving \(a_i\) are affine, and \(\Gamma(x(s))\) is convex. Continuity and compactness of \([0,1]^n\) therefore imply a unique global minimizer \(s^\star\). By the exact-potential identity established above, this minimizer is a Nash equilibrium of the normalized game and hence of the original baseline game.

Conversely, let \(\bar s\) be a Nash equilibrium. The exact-potential identity implies that each \(\bar s_i\) minimizes \(\Phi(\cdot,\bar s_{-i})\) on \([0,1]\). The corresponding first-order conditions are
\[
    \frac{\partial\Phi(\bar s)}{\partial s_i}
    (t_i-\bar s_i)
    \geq0,
    \qquad i\in N,\quad t_i\in[0,1].
\]
Summing these inequalities and applying convexity yields
\[
    \Phi(t)
    \geq
    \Phi(\bar s)+\nabla\Phi(\bar s)^\top(t-\bar s)
    \geq
    \Phi(\bar s),
    \qquad t\in[0,1]^n.
\]
Thus \(\bar s\) is a global minimizer of \(\Phi\) and must equal \(s^\star\). The baseline game therefore has a unique Nash equilibrium under the exact potential condition.

\section{Proofs for the Trade-mediated Game}
\label{app:trade_mediated_game}

The derivative-based arguments below use \(c_i\in C^1\) and \(\Gamma_i,\phi_i\in C^2\) on their respective domains.

\subsection{Proof of Theorem~\ref{thm:supermodularity}}
\label{app:proof_supermodularity}

For \(u_i=-J_i\), with \(J_i\) defined in \eqref{eq:trade_mediated_game},
\[
    \frac{\partial^2 u_i(s)}{\partial s_i\,\partial s_j}
    =
    Y_i\left[
        \kappa_iG_{ij}\phi_i''\!\bigl(m_i(s)\bigr)
        -e_i e_j\Gamma_i''\!\bigl(x(s)\bigr)
    \right]
    \geq0,
    \qquad j\neq i,
\]
where the inequality follows from \eqref{eq:supermodularity_condition}. Thus \(u_i\) has increasing differences between its own strategy and the other countries' strategies. Supermodularity in its own strategy holds automatically because \([0,1]\) is totally ordered. Together with continuity of the payoffs and the compact lattice strategy sets, these properties establish supermodularity of \(\mathcal{G}\).

\subsection{Proof of Corollary~\ref{cor:weakly_convex_climate_burden}}
\label{app:proof_weakly_convex_climate_burden}

The stated curvature bound implies, for every feasible \(s\) and every \(i\neq j\),
\[
    e_i e_j\Gamma_i''\!\bigl(x(s)\bigr)
    \leq
    e_i e_j\varepsilon
    \leq
    \kappa_iG_{ij}\phi_i''\!\bigl(m_i(s)\bigr).
\]
This is condition~\eqref{eq:supermodularity_condition}, so Theorem~\ref{thm:supermodularity} applies. If all climate-burden functions are linear, then \(\Gamma_i''=0\) for every \(i\), and the same condition follows directly from \(\kappa_i\geq0\), \(G_{ij}\geq0\), and convexity of \(\phi_i\).

\subsection{Cross-partial Asymmetry Induced by Policy Misalignment}
\label{app:network_breaks_potential}

For the normalized cost \(\widetilde{J}_i=J_i/Y_i\), the cross-partials are
\[
    \begin{aligned}
        \frac{\partial^2\widetilde{J}_i(s)}{\partial s_i\,\partial s_j}
        &=
        e_i e_j\Gamma_i''\!\bigl(x(s)\bigr)
        -\kappa_iG_{ij}\phi_i''\!\bigl(m_i(s)\bigr),
        \\
        \frac{\partial^2\widetilde{J}_j(s)}{\partial s_j\,\partial s_i}
        &=
        e_i e_j\Gamma_j''\!\bigl(x(s)\bigr)
        -\kappa_jG_{ji}\phi_j''\!\bigl(m_j(s)\bigr).
    \end{aligned}
\]
Under the common-curvature condition in \eqref{eq:common_damage_curvature}, the climate-burden contributions coincide. An exact potential for the normalized network game therefore requires
\[
    \kappa_iG_{ij}\phi_i''\!\bigl(m_i(s)\bigr)
    =
    \kappa_jG_{ji}\phi_j''\!\bigl(m_j(s)\bigr),
    \qquad i\neq j,\quad s\in[0,1]^n.
\]
This equality is not guaranteed by the network assumptions: directed trade influences, country-specific sensitivities, and heterogeneous misalignment costs can produce unequal cross-effects. If the equality fails, the normalized network game is not an exact potential game. Thus the baseline potential structure need not persist after introducing policy misalignment.

\subsection{Proof of Proposition~\ref{prop:cs_cost_damage}}
\label{app:proof_cs_cost_damage}

Under the parameterization in Section~\ref{subsec:comparative_statics} and the additional assumptions \(c_i'\geq0\) and \(\Gamma_i'>0\) used for this comparison,
\[
    \frac{\partial^2u_i}{\partial s_i\,\partial\beta_i}
    =
    Y_i e_i\Gamma_i'\!\bigl(x(s)\bigr)
    >0,
    \qquad
    \frac{\partial^2u_i}{\partial s_i\,\partial\alpha_i}
    =
    -e_i c_i'(s_i)
    \leq0.
\]
Hence \(u_i\) has increasing differences in \((s_i,\beta_i)\) and \((s_i,-\alpha_i)\), and is independent of the other countries' shifters. By hypothesis, the game remains supermodular throughout the parameter range being compared, with \(\Gamma_i''\) replaced by \(\beta_i\Gamma_i''\) in \eqref{eq:supermodularity_condition}. Monotone comparative statics for supermodular games therefore yields, whenever \(\beta'\geq\beta\) and \(\alpha'\leq\alpha\),
\[
    \begin{aligned}
        s^{\min}(\beta',\alpha')
        &\geq s^{\min}(\beta,\alpha),
        \\
        s^{\max}(\beta',\alpha')
        &\geq s^{\max}(\beta,\alpha).
    \end{aligned}
\]

\subsection{Proof of Proposition~\ref{prop:cs_laggard}}
\label{app:proof_cs_laggard}

Fix \(i\) and \(s_{-i}\), so \(\bar{s}_i\) is fixed. Convexity of \(\phi_i\) and its minimum at zero imply
\[
    \frac{\partial^2u_i}{\partial s_i\,\partial\kappa_i}
    =
    -Y_i\phi_i'\!\bigl(s_i-\bar{s}_i\bigr)
    \geq0,
    \qquad s_i\in[0,\bar{s}_i].
\]
Thus the payoff has increasing differences in \((s_i,\kappa_i)\) on the fixed interval \([0,\bar{s}_i]\). Strict convexity of the mitigation term and convexity of the remaining cost terms ensure a unique best response.

For \(\kappa_i'\geq\kappa_i\), let
\[
    a=\operatorname{BR}_i(s_{-i};\kappa_i),
    \qquad
    b=\operatorname{BR}_i(s_{-i};\kappa_i').
\]
Both lie in \([0,\bar{s}_i]\) by hypothesis. If \(b<a\), optimality of \(b\), increasing differences, and uniqueness of \(a\) give
\[
    \begin{aligned}
        0
        &\geq u_i(a,s_{-i};\kappa_i')-u_i(b,s_{-i};\kappa_i')
        \\
        &\geq u_i(a,s_{-i};\kappa_i)-u_i(b,s_{-i};\kappa_i)
        >0,
    \end{aligned}
\]
a contradiction. Therefore \(b\geq a\), proving the result.

\section{Proofs for Zeroth-Order Dynamics and Convergence}
\label{app:zeroth_order_dynamics}

\subsection{Proof of Lemma~\ref{lem:unique_continuous_equilibrium}}
\label{app:proof_unique_continuous_equilibrium}

Continuity and strict convexity of each country's cost in its own strategy ensure that the best-response map \(B:[0,1]^n\to[0,1]^n\) is well defined and single-valued. Under \eqref{eq:contractive_best_response}, \(B\) is a contraction on the complete metric space \([0,1]^n\) equipped with the sup norm. The Banach fixed-point theorem therefore gives a unique fixed point \(s^*\). Since the fixed points of \(B\) are precisely the Nash equilibria, the continuous game has a unique Nash equilibrium.

\subsection{Proof of Theorem~\ref{thm:ordinal_neighborhood_convergence}}
\label{app:proof_ordinal_neighborhood_convergence}

Let
\[
    D(s):=\lVert s-s^*\rVert_\infty,
    \qquad
    R_\delta:=\frac{\delta}{1-\rho}.
\]
Since \(B(s^*)=s^*\), the contraction inequality in \eqref{eq:contractive_best_response} gives
\[
    \left|b_i(s_{-i})-s_i^*\right|
    \leq\rho D(s),
    \qquad i\in N.
\]
Suppose country \(i\) updates from \(s\) to \(s^+\). Strict concavity implies that any nonstationary update moves one grid step in the direction of \(b_i(s_{-i})\). The new action either lies between the old action and the continuous best response or overshoots that response by less than \(\delta\). Including stationary updates, this yields
\[
    \begin{aligned}
        \left|s_i^+-s_i^*\right|
        &\leq
        \max\left\{|s_i-s_i^*|,\rho D(s)+\delta\right\},
        \\
        D(s^+)
        &\leq
        \max\left\{D(s),\rho D(s)+\delta\right\}.
    \end{aligned}
\]
If \(D(s)\leq R_\delta\), then \(\rho D(s)+\delta\leq\rho R_\delta+\delta=R_\delta\). Hence the neighborhood in \eqref{eq:equilibrium_neighborhood} is forward invariant. Outside this neighborhood, \(\rho D(s)+\delta<D(s)\), so the maximal deviation cannot increase.

Consider a complete update cycle starting at \(s^t\), with \(M:=D(s^t)>R_\delta\). Throughout the cycle, \(D(s)\leq M\). The coordinatewise bound above implies that any coordinate whose deviation is below \(M\) remains strictly below \(M\), because \(\rho M+\delta<M\). If a coordinate still has deviation \(M\) when selected, then
\[
    |s_i-b_i(s_{-i})|
    \geq M-\rho D(s)
    \geq(1-\rho)M
    >\delta.
\]
Its best response lies in the direction of \(s_i^*\), so the update moves one grid step in that direction and strictly reduces its deviation. Thus, after every complete cycle starting outside the neighborhood,
\[
    D(s^{t+n})<D(s^t).
\]
Because \(S^\delta\) is finite, \(D\) takes only finitely many values on the trajectory. The dynamics therefore enter the forward-invariant neighborhood in finite time.

Finally, if a complete cycle produces no change, each country weakly prefers its current action to both adjacent feasible grid actions. Concavity makes this local grid optimality sufficient for optimality over the entire grid. Hence every terminal profile is a Nash equilibrium of the discretized game.

\subsection{Proof of the Bound in Remark~\ref{rem:discretized_equilibrium_multiplicity}}
\label{app:proof_discretized_equilibrium_bound}

Let \(s^{\delta,*}\) be a Nash equilibrium of the discretized game. Strict concavity places each grid best response within \(\delta\) of the corresponding continuous best response, so
\[
    \lVert s^{\delta,*}-B(s^{\delta,*})\rVert_\infty
    \leq\delta.
\]
Using \(B(s^*)=s^*\) and \eqref{eq:contractive_best_response},
\[
    \begin{aligned}
        \lVert s^{\delta,*}-s^*\rVert_\infty
        &\leq
        \lVert s^{\delta,*}-B(s^{\delta,*})\rVert_\infty
        +\lVert B(s^{\delta,*})-B(s^*)\rVert_\infty
        \\
        &\leq\delta+\rho\lVert s^{\delta,*}-s^*\rVert_\infty.
    \end{aligned}
\]
Rearranging gives
\[
    \lVert s^{\delta,*}-s^*\rVert_\infty
    \leq\frac{\delta}{1-\rho}.
\]
Thus every sequence of discretized Nash equilibria converges to \(s^*\) as \(\delta\to0\).

\subsection{Proof of Proposition~\ref{prop:climate_contractive_stability}}
\label{app:proof_climate_contractive_stability}

For this derivative-based proof, take \(c_i,\Gamma_i,\phi_i\in C^2\) on their respective domains. Fix \(i\) and write \(F_i:=\partial J_i/\partial s_i\), with \(J_i\) defined in \eqref{eq:trade_mediated_game}. Its derivatives satisfy
\[
    \begin{aligned}
        \frac{\partial F_i(s)}{\partial s_i}
        &=e_i c_i''(s_i)
        +Y_i e_i^2\Gamma_i''\!\bigl(x(s)\bigr)
        +Y_i\kappa_i\phi_i''\!\bigl(m_i(s)\bigr)
        \geq e_i\mu_i>0,
        \\
        \frac{\partial F_i(s)}{\partial s_j}
        &=Y_i\left[
            e_i e_j\Gamma_i''\!\bigl(x(s)\bigr)
            -\kappa_iG_{ij}\phi_i''\!\bigl(m_i(s)\bigr)
        \right]
        \leq0,
        \qquad j\neq i,
    \end{aligned}
\]
where the inequalities follow from \eqref{eq:uniform_strong_convexity}, convexity of \(\Gamma_i\) and \(\phi_i\), and \eqref{eq:supermodularity_condition}. Using \(\sum_{j\neq i}G_{ij}=1\) and \(0\leq\phi_i''\leq L_{\phi_i}\), we obtain the uniform bound
\[
    \begin{aligned}
        \frac{\sum_{j\neq i}\left|\partial F_i(s)/\partial s_j\right|}
             {\partial F_i(s)/\partial s_i}
        &\leq
        \frac{Y_i\kappa_i\phi_i''\!\bigl(m_i(s)\bigr)}
             {e_i\mu_i+Y_i\kappa_i\phi_i''\!\bigl(m_i(s)\bigr)}
        \\
        &\leq
        \rho_i
        :=
        \frac{Y_i\kappa_iL_{\phi_i}}
             {e_i\mu_i+Y_i\kappa_iL_{\phi_i}}
        <1.
    \end{aligned}
\]

To apply this bound directly to constrained best responses, take opponent profiles \(p,p'\in[0,1]^{n-1}\) and let \(a=b_i(p)\), \(a'=b_i(p')\). The claim is immediate if \(a=a'\); otherwise, interchange the two profiles if necessary so that \(a>a'\). The constrained first-order conditions give
\[
    F_i(a,p)\leq0\leq F_i(a',p').
\]
Set \(d:=a-a'>0\), \(h:=\lVert p-p'\rVert_\infty\), and \(\gamma(\tau):=(a'+\tau d,p'+\tau(p-p'))\) for \(\tau\in[0,1]\). Integrating along this segment and applying the uniform bound above gives
\[
    \begin{aligned}
        0
        &\geq F_i(a,p)-F_i(a',p')
        \\
        &=\int_0^1\left[
            d\frac{\partial F_i}{\partial s_i}\!\bigl(\gamma(\tau)\bigr)
            +\sum_{j\neq i}(p_j-p_j')
            \frac{\partial F_i}{\partial s_j}\!\bigl(\gamma(\tau)\bigr)
        \right]d\tau
        \\
        &\geq
        (d-\rho_i h)
        \int_0^1
        \frac{\partial F_i}{\partial s_i}\!\bigl(\gamma(\tau)\bigr)
        \,d\tau.
    \end{aligned}
\]
The final integral is strictly positive, so \(d\leq\rho_i h\). Consequently,
\[
    |b_i(p)-b_i(p')|
    \leq\rho_i\lVert p-p'\rVert_\infty.
\]
This argument covers both interior and boundary optima. Taking the maximum over countries yields
\[
    \lVert B(s)-B(s')\rVert_\infty
    \leq\rho\lVert s-s'\rVert_\infty,
    \qquad
    \rho:=\max_{i\in N}\rho_i<1.
\]
Thus the full best-response map satisfies \eqref{eq:contractive_best_response} with the stated contraction bound.

\section{Proofs for Climate Leadership}
\label{app:climate_leadership}

\subsection{Proofs for the Benchmark Two-Stage Public-Commitment Game}
\label{app:two_stage_commitment_game}

\begin{proof}[Proof of Lemma~\ref{lem:well_defined_continuation}]
Fix a candidate \(\ell\) and a feasible commitment \(a_\ell\in A_\ell\). Holding \(s_\ell=a_\ell\) fixed preserves the followers' compact lattice strategy sets, payoff continuity, and increasing differences under \eqref{eq:supermodularity_condition}. Hence the continuation game is supermodular. The original cost functions and network weights remain unchanged; only country \(\ell\)'s action is fixed.

For a follower profile \(z\in[0,1]^{|F_\ell|}\), the continuation best-response map is \(B_{F_\ell}^{a_\ell}(z):=(B(a_\ell,z))_{F_\ell}\). Applying \eqref{eq:contractive_best_response} to two full profiles with the same leader coordinate gives
\[
    \begin{aligned}
        \left\|B_{F_\ell}^{a_\ell}(z)-B_{F_\ell}^{a_\ell}(z')\right\|_\infty
        &\leq
        \left\|B(a_\ell,z)-B(a_\ell,z')\right\|_\infty
        \\
        &\leq
        \rho\left\|(a_\ell,z)-(a_\ell,z')\right\|_\infty
        \\
        &=\rho\|z-z'\|_\infty.
    \end{aligned}
\]
Thus \(B_{F_\ell}^{a_\ell}\) is a contraction on the complete metric space \([0,1]^{|F_\ell|}\). The Banach fixed-point theorem gives a unique fixed point \(r^\ell(a_\ell)\), which is the unique pure-strategy Nash equilibrium of the continuation game.

To establish monotonicity, take \(a_\ell'\geq a_\ell\). Supermodularity and single-valued best responses imply that \(B_{F_\ell}^{a_\ell}(z)\) is weakly increasing in both the follower profile \(z\) and the fixed commitment \(a_\ell\). Starting from \(z^0=r^\ell(a_\ell)\), consider the iteration
\[
    z^{t+1}:=B_{F_\ell}^{a_\ell'}(z^t),
    \qquad t=0,1,\ldots.
\]
Its first step satisfies
\[
    z^1
    =B_{F_\ell}^{a_\ell'}(z^0)
    \geq B_{F_\ell}^{a_\ell}(z^0)
    =z^0.
\]
Monotonicity in \(z\) then implies \(z^{t+1}\geq z^t\) for every \(t\). By contraction, the iteration converges to \(r^\ell(a_\ell')\), so \(r^\ell(a_\ell')\geq r^\ell(a_\ell)\), proving \eqref{eq:unique_continuation_monotonicity}.

At the baseline commitment, the simultaneous Nash equilibrium satisfies \(B_{F_\ell}^{s_\ell^N}(s_{F_\ell}^N)=s_{F_\ell}^N\). Uniqueness therefore gives \(r^\ell(s_\ell^N)=s_{F_\ell}^N\), and \eqref{eq:leader_reduced_cost} implies \(V_\ell(s_\ell^N)=J_\ell(s^N)\).
\end{proof}

\begin{proof}[Proof of Corollary~\ref{cor:continuation_lipschitz_bound}]
For arbitrary \(a_\ell,a_\ell'\in A_\ell\), write
\[
    h:=|a_\ell'-a_\ell|,
    \qquad
    d:=\left\|r^\ell(a_\ell')-r^\ell(a_\ell)\right\|_\infty.
\]
The followers' equilibrium conditions and \eqref{eq:contractive_best_response}, applied to the corresponding full profiles, yield
\[
    \begin{aligned}
        d
        &=
        \left\|
            B_{F_\ell}^{a_\ell'}\!\left(r^\ell(a_\ell')\right)
            -B_{F_\ell}^{a_\ell}\!\left(r^\ell(a_\ell)\right)
        \right\|_\infty
        \\
        &\leq
        \left\|
            B\!\left(a_\ell',r^\ell(a_\ell')\right)
            -B\!\left(a_\ell,r^\ell(a_\ell)\right)
        \right\|_\infty
        \\
        &\leq\rho\max\{h,d\}.
    \end{aligned}
\]
If \(d>h\), then \(d>0\) and the last inequality implies \(d\leq\rho d<d\), a contradiction. Hence \(d\leq h\), and substituting this relation gives \(d\leq\rho h\). This proves \eqref{eq:continuation_lipschitz_bound} and continuity of \(r^\ell\).

For \(a_\ell'>a_\ell\), combining this bound with \eqref{eq:unique_continuation_monotonicity} yields
\[
    0
    \leq r_j^\ell(a_\ell')-r_j^\ell(a_\ell)
    \leq\rho(a_\ell'-a_\ell)
    <a_\ell'-a_\ell,
    \qquad j\in F_\ell.
\]
If a follower also satisfies \(r_j^\ell(a_\ell)\leq a_\ell\), then
\[
    r_j^\ell(a_\ell')
    \leq r_j^\ell(a_\ell)+\rho(a_\ell'-a_\ell)
    \leq a_\ell+\rho(a_\ell'-a_\ell)
    <a_\ell',
\]
which establishes the stated implication for followers initially at or below the leader.
\end{proof}

\begin{proof}[Proof of Theorem~\ref{thm:profitable_climate_leadership}]
Choose \(\ell\in\arg\max_{i\in N}s_i^N\) satisfying the right-differentiability and strict-response conditions. Since \(G_{\ell j}\geq0\), \(G_{\ell\ell}=0\), and \(\sum_{j\in F_\ell}G_{\ell j}=1\),
\[
    m_\ell(s^N)
    =s_\ell^N-\sum_{j\in F_\ell}G_{\ell j}s_j^N
    \geq0.
\]
Convexity of \(\phi_\ell\) and its minimum at zero imply \(\phi_\ell'(m_\ell(s^N))\geq0\). Interiority gives \(x^N:=x(s^N)>0\); strict monotonicity and convexity of \(\Gamma_\ell\) then imply \(\Gamma_\ell'(x^N)>0\). Consequently, for every \(j\in F_\ell\),
\[
    \frac{\partial J_\ell}{\partial s_j}(s^N)
    =
    -Y_\ell
    \left[
        e_j\Gamma_\ell'(x^N)
        +\kappa_\ell G_{\ell j}
        \phi_\ell'\!\bigl(m_\ell(s^N)\bigr)
    \right]
    <0.
\]

At the interior simultaneous Nash equilibrium, country \(\ell\)'s first-order condition is
\[
    \frac{\partial J_\ell}{\partial s_\ell}(s^N)=0.
\]
By \eqref{eq:unique_continuation_monotonicity}, the right derivatives of all follower responses are nonnegative, and at least one is strictly positive by hypothesis. Evaluating the chain-rule decomposition in \eqref{eq:leader_reduced_cost_derivative} at \(a_\ell=s_\ell^N\), using \(r^\ell(s_\ell^N)=s_{F_\ell}^N\), therefore gives
\[
    \begin{aligned}
        V_\ell'(s_\ell^N)
        &=
        \frac{\partial J_\ell}{\partial s_\ell}(s^N)
        +\sum_{j\in F_\ell}
        \frac{\partial J_\ell}{\partial s_j}(s^N)
        \frac{d r_j^\ell}{d a_\ell}(s_\ell^N)
        \\
        &=
        \sum_{j\in F_\ell}
        \frac{\partial J_\ell}{\partial s_j}(s^N)
        \frac{d r_j^\ell}{d a_\ell}(s_\ell^N)
        <0.
    \end{aligned}
\]
The direct first-order effect is zero, while the induced follower-response effect is strictly negative.

Right-differentiability gives
\[
    V_\ell(s_\ell^N+\varepsilon)-V_\ell(s_\ell^N)
    =V_\ell'(s_\ell^N)\varepsilon+o(\varepsilon),
    \qquad\varepsilon\downarrow0.
\]
Since \(V_\ell'(s_\ell^N)<0\) and \(s_\ell^N<1\), every sufficiently small positive \(\varepsilon\) yields a feasible commitment with \(V_\ell(s_\ell^N+\varepsilon)<V_\ell(s_\ell^N)\). By \eqref{eq:profitable_commitment_set}, these commitments belong to \(\mathcal{C}_\ell\), so \(\mathcal{C}_\ell\neq\varnothing\).
\end{proof}

\subsection{Proof of Proposition~\ref{prop:country_specific_profitable_commitment}}
\label{app:proof_country_specific_profitable_commitment}

\begin{proof}
At the interior Nash equilibrium, country \(\ell\)'s first-order condition is
\[
    \frac{\partial J_\ell}{\partial s_\ell}(s^N)=0.
\]
For each follower \(j\in F_\ell\), the cost function in \eqref{eq:trade_mediated_game} gives
\[
    \frac{\partial J_\ell}{\partial s_j}(s^N)
    =
    -Y_\ell
    \left[
        e_j\Gamma_\ell'(x^N)
        +\kappa_\ell G_{\ell j}\phi_\ell'\!\bigl(m_\ell(s^N)\bigr)
    \right].
\]
Using \(r^\ell(s_\ell^N)=s_{F_\ell}^N\), substitute these derivatives into the chain-rule identity in \eqref{eq:leader_reduced_cost_derivative} to obtain
\[
    \begin{aligned}
        -V_\ell'(s_\ell^N)
        &=-\sum_{j\in F_\ell}
        \frac{\partial J_\ell}{\partial s_j}(s^N)
        \frac{d r_j^\ell}{d a_\ell}(s_\ell^N)
        \\
        &=Y_\ell\sum_{j\in F_\ell}
        \frac{d r_j^\ell}{d a_\ell}(s_\ell^N)
        \left[
            e_j\Gamma_\ell'(x^N)
            +\kappa_\ell G_{\ell j}\phi_\ell'\!\bigl(m_\ell(s^N)\bigr)
        \right].
    \end{aligned}
\]
Separating the climate and alignment terms yields the definition and decomposition in \eqref{eq:leadership_incentive_index}.

Right-differentiability implies
\[
    V_\ell(s_\ell^N+\varepsilon)-V_\ell(s_\ell^N)
    =-\mathcal{I}_\ell\varepsilon+o(\varepsilon),
    \qquad\varepsilon\downarrow0.
\]
If \(\mathcal{I}_\ell>0\), this difference is strictly negative for every sufficiently small positive \(\varepsilon\). Since \(s_\ell^N<1\), these increases can be chosen within the feasible commitment interval. They therefore belong to the set in \eqref{eq:profitable_commitment_set}, proving \(\mathcal{C}_\ell\neq\varnothing\).

To verify the sufficient condition, use continuation monotonicity in \eqref{eq:unique_continuation_monotonicity} to obtain
\[
    \frac{d r_j^\ell}{d a_\ell}(s_\ell^N)\geq0,
    \qquad j\in F_\ell.
\]
If at least one derivative is strictly positive, then \(e_j>0\) and \(G_{\ell j}\geq0\) imply
\[
    \sum_{j\in F_\ell}e_j\frac{d r_j^\ell}{d a_\ell}(s_\ell^N)>0,
    \qquad
    \sum_{j\in F_\ell}G_{\ell j}\frac{d r_j^\ell}{d a_\ell}(s_\ell^N)\geq0.
\]
Interiority gives \(x^N>0\), and strict monotonicity and convexity of \(\Gamma_\ell\) imply \(\Gamma_\ell'(x^N)>0\). Thus the climate term in \eqref{eq:leadership_incentive_index} is strictly positive. If \(m_\ell(s^N)\geq0\), convexity of \(\phi_\ell\) and its minimum at zero imply \(\phi_\ell'(m_\ell(s^N))\geq0\). Since \(Y_\ell>0\) and \(\kappa_\ell\geq0\), the alignment term is nonnegative. Hence \(\mathcal{I}_\ell>0\), and the first part of the proof gives \(\mathcal{C}_\ell\neq\varnothing\).
\end{proof}

\subsection{Proof of Corollary~\ref{cor:stagewise_profitable_commitment}}
\label{app:proof_stagewise_profitable_commitment}

Fix a commitment round and write \(s=s^q\). By the chain-rule decomposition in \eqref{eq:stagewise_commitment_derivative},
\[
V_\ell'(s_\ell)=D_\ell-H_\ell.
\]
If \(H_\ell>D_\ell\), then \(V_\ell'(s_\ell)<0\). Right-differentiability and \(s_\ell<1\) therefore imply
\[
V_\ell(s_\ell+\varepsilon)-V_\ell(s_\ell)=V_\ell'(s_\ell)\varepsilon+o(\varepsilon)<0
\]
for all sufficiently small \(\varepsilon>0\). Hence a profitable higher commitment exists.

For the particular case of a previously uncommitted country playing an interior best response, \(D_\ell=\partial J_\ell(s)/\partial s_\ell=0\). If \(m_\ell(s)\geq0\), convexity of \(\phi_\ell\) and its minimum at zero imply \(\phi_\ell'(m_\ell(s))\geq0\). Since \(s_\ell\in(0,1)\), we also have \(x(s)>0\), so \(\Gamma_\ell'(x(s))>0\). Thus, for every remaining strategic country \(j\neq\ell\),
\[
\frac{\partial J_\ell}{\partial s_j}(s)=-Y_\ell\left[e_j\Gamma_\ell'\!\bigl(x(s)\bigr)+\kappa_\ell G_{\ell j}\phi_\ell'\!\bigl(m_\ell(s)\bigr)\right]<0.
\]
By continuation monotonicity, \((r_j^\ell)'(s_\ell)\geq0\) for all remaining strategic countries, while the coordinates of other committed leaders are fixed. A strictly positive response from at least one remaining strategic country therefore gives
\[
H_\ell=-\sum_{j\neq\ell}\frac{\partial J_\ell}{\partial s_j}(s)(r_j^\ell)'(s_\ell)>0=D_\ell.
\]
For an existing leader, the current commitment need not be an unconstrained best response, so \(D_\ell\) need not vanish; the same condition \(H_\ell>D_\ell\) still establishes local profitability.

\subsection{Proof of Theorem~\ref{thm:finite_commitment_stabilization}}
\label{app:proof_finite_commitment_stabilization}

Consider a commitment opportunity at profile \(s^q\). If the selected country rejects its proposal, then \(s^{q+1}=s^q\). Otherwise, suppose country \(\ell\) raises its commitment from \(s_\ell^q\) to \(a>s_\ell^q\). Holding \(\ell\) at \(s_\ell^q\) reproduces the current continuation equilibrium among the remaining uncommitted countries, regardless of whether \(\ell\) is a new or an existing leader. By the monotonicity argument of Lemma~\ref{lem:well_defined_continuation}, increasing its fixed action to \(a\), with all other commitments held fixed, weakly increases the continuation equilibrium of those countries. Country \(\ell\)'s action strictly increases and all other existing leaders' actions remain unchanged. Hence
\[
s^{q+1}\geq s^q.
\]
The profiles are therefore componentwise nondecreasing and bounded in \([0,1]^n\). Consequently, any infinite path converges componentwise.

Under the \(\delta\)-commitment protocol, each accepted step in \eqref{eq:one_step_commitment} increases the selected country's action by \(\delta\), apart from a possible final truncated step to one. Because actions never decrease from their initial levels, country \(\ell\) can accept at most
\[
\left\lceil\frac{1-s_\ell^N}{\delta}\right\rceil
\]
such updates. Any increases it experiences before becoming a leader only reduce its remaining upward range. Summing these bounds over countries gives
\[
M_\delta\leq\sum_{\ell\in N}\left\lceil\frac{1-s_\ell^N}{\delta}\right\rceil,
\]
which is \eqref{eq:commitment_update_bound}. Hence only finitely many accepted updates are possible. Because opportunities follow a fixed cyclic order, the protocol then encounters a complete cycle without an accepted proposal and terminates after finitely many opportunities.

During the terminating cycle, the profile and all existing commitments remain unchanged. Each country therefore rejects its prescribed upward step at the same terminal profile \(s^Q\), which gives
\[
V_\ell\!\left(\min\{1,s_\ell^Q+\delta\}\right)\geq V_\ell(s_\ell^Q),\qquad \ell\in N,
\]
where each reduced cost is evaluated holding the other existing commitments fixed. Thus the terminal profile has no profitable prescribed one-step upward commitment. The bound counts accepted commitments, not the lower-level adjustments required for continuation re-equilibration.

\subsection{Proof of Theorem~\ref{thm:myopic_defection}}
\label{app:proof_myopic_defection}

Let \(a>s_\ell^N\) and define \(d:=a-s_\ell^N>0\). Since \(r^\ell(s_\ell^N)=s_{F_\ell}^N\), the continuation monotonicity in \eqref{eq:unique_continuation_monotonicity} and the Lipschitz bound in \eqref{eq:continuation_lipschitz_bound} give
\[
0\leq r^\ell(a)-s_{F_\ell}^N,\qquad \left\|r^\ell(a)-s_{F_\ell}^N\right\|_\infty\leq\rho d.
\]
By the definition of the myopic best response and the simultaneous Nash equilibrium,
\[
\widehat{a}=b_\ell\!\bigl(r^\ell(a)\bigr),\qquad s_\ell^N=b_\ell(s_{F_\ell}^N).
\]
To compare these best responses, apply \eqref{eq:contractive_best_response} to full input profiles with country \(\ell\)'s own coordinate held equal. Because \(b_\ell\) depends only on the other countries' actions,
\[
\begin{aligned}
\left|\widehat{a}-s_\ell^N\right|&=\left|b_\ell\!\bigl(r^\ell(a)\bigr)-b_\ell(s_{F_\ell}^N)\right|\\
&\leq\rho\left\|r^\ell(a)-s_{F_\ell}^N\right\|_\infty\\
&\leq\rho^2d.
\end{aligned}
\]
Monotonicity of the best response, together with \(r^\ell(a)\geq s_{F_\ell}^N\), implies \(\widehat{a}\geq s_\ell^N\). Since \(\rho<1\) and \(d>0\),
\[
s_\ell^N\leq\widehat{a}\leq s_\ell^N+\rho^2d<s_\ell^N+d=a,
\]
proving \eqref{eq:myopic_defection_bound}. Finally, \(\widehat{a}\) is the unique minimizer of the strictly convex function \(J_\ell(\cdot,r^\ell(a))\). Because \(\widehat{a}\neq a\),
\[
J_\ell\!\bigl(\widehat{a},r^\ell(a)\bigr)<J_\ell\!\bigl(a,r^\ell(a)\bigr).
\]
Thus the downward myopic revision is strictly profitable while the continuation response is held fixed.

\end{document}